\documentclass{article}
\usepackage{indentfirst}
\usepackage{enumitem,float}
\usepackage[title,titletoc]{appendix}
\usepackage{amsmath,amssymb,amsthm,mathrsfs,authblk}
\usepackage{stmaryrd,dsfont}
\usepackage{tikz}
\usepackage[colorlinks=true,linkcolor=teal,citecolor=cyan,urlcolor=teal]{hyperref}
\usepackage{microtype}
\numberwithin{equation}{section}
\newtheorem{theorem}{Theorem}[section]
\newtheorem{proposition}[theorem]{Proposition}
\newtheorem{lemma}[theorem]{Lemma}
\newtheorem{corollary}[theorem]{Corollary}
\newtheorem{definition}[theorem]{Definition}
\newtheorem{remark}[theorem]{Remark}
\theoremstyle{definition}
\newtheorem{assumption}{Assumption}

\theoremstyle{plain}
\newcommand{\bbR}{\mathbb R}
\newcommand{\e}{\varepsilon}
\newcommand{\bH}{\mathbb H}
\newcommand{\db}[1]{\llbracket#1\rrbracket}
\newcommand{\dso}{\mathds{1}}
\newcommand{\dd}{\,\mathrm d}

\newcommand{\Hr}{H_{\mathrm r}}
\newcommand{\pos}[1]{\left(#1\right)_+}
\newcommand{\norm}[1]{\lVert#1\rVert}
\allowdisplaybreaks[2]
\AddToHook{cmd/thebibliography/after}{\setlength{\itemsep}{1pt}}

\title{A Hamilton-Jacobi approach for asymptotic propagation speed of a field-road model, II: Dynamic boundary conditions}
\author[1]{Haomin Huang\footnote{Corresponding author, E-mail: huanghaomin89@hotmail.com.}}

\author[2]{Yingchun Qi\footnote{E-mail: qiyingchun@fyust.edu.cn.}}

\author[3]{Linlin Su}

\affil[1]{School of Mathematics and Physics, China University of Geosciences, Wuhan 430074, P.R. China}

\affil[2]{School of Arts and Sciences, Fuyao University of Science and Technology,
 Fuzhou, Fujian 350109, China}

\affil[3]{Department of Mathematics,
 Southern University of Science and Technology,
 Shenzhen 518055, P.R. China}
\date{}
\begin{document}
\maketitle

\begin{abstract}
\setlength{\emergencystretch}{1em}
We study a Hamilton--Jacobi obstacle problem with a dynamic boundary condition on a road separating two half-planes. We identify the flux limiter and prove a comparison principle for singular initial traces. For convex initial costs on the road, we derive a Hopf--Lax formula and its dual. A change of time variable accounts for road storage through a single constraint on the time available for population growth along each path. We apply these results to the Fisher--KPP equation with field diffusivity one and road diffusivity $D_{\rm r}$. For compactly supported data, the road increases the horizontal spreading speed if and only if $D_{\rm r}>2$. For $1<D_{\rm r}\le2$, it slows the decay of the density far ahead of the front along the road while leaving all speeds unchanged. For data supported in a strip with exponential tails along the road, we identify three critical decay rates separating four types of fronts when $D_{\rm r}>2$. For a range of intermediate decay rates, a straight segment joins two curved portions of the front. The tail then increases the speed in some oblique directions while leaving the horizontal speed equal to that for compactly supported data.


\end{abstract}

\clearpage
\tableofcontents

\section{Introduction}\label{sec:intro}

In recent years, much attention has focused on how fast diffusion along a road can accelerate biological invasions. In Europe, human transport has contributed to the long-distance dispersal of the pine processionary moth \cite{Robinet2012}. Roads also serve as corridors for animal movement. In south-western Australia, dingoes and foxes were observed more frequently on unpaved roads than in the surrounding landscape \cite{Raiter2018}. In western Canada, wolves travelled faster along roads and seismic lines than through the forest \cite{McKenzie2012,Dickie2017,Dickie2020}.

Berestycki, Roquejoffre, and Rossi \cite{Berestycki2013} introduced a model in which a population in a half-plane grows according to the Fisher--KPP equation and exchanges individuals with a population diffusing along its boundary. For compactly supported initial data, they proved that spreading along the road is enhanced if and only if the road diffusivity exceeds twice that of the field. They traced the factor two to the absence of growth on the road \cite{Berestycki2013Effects}. Indeed, with equal linearized growth rates and no advection, any road diffusivity greater than that of the field suffices. They subsequently determined the expansion shape and the directions of enhanced spreading \cite{Berestycki2016}.

The threshold of twice the field diffusivity persists both for spatially periodic exchange rates along the road, as shown by Giletti, Monsaingeon, and Zhou \cite{Giletti2015}, and for nonlocal exchange between the road and the field, as shown by Pauthier \cite{Pauthier2016}. As the exchange kernels concentrate on the road, the spreading speed converges to that of the local model \cite{Pauthier2015}.

A different limit connects coupled systems to scalar equations with effective boundary conditions. For travelling waves in a strip with an ignition reaction, Dietrich \cite{Dietrich2015} obtained a Wentzell boundary condition by letting the exchange rate between the road and the field tend to infinity.

We study a class of equations in which a single density is continuous across a road separating two half-planes. Li and Wang \cite{Li2017} derived the effective boundary condition in this setting by letting the width of a highly diffusive layer tend to zero. For compactly supported data, they showed that any positive tangential conductivity in the resulting road condition enhances horizontal spreading. Chen, He, and Wang \cite{Chen2023} determined the expansion shape and the spreading speeds in all directions.

Here we allow the road to store mass and investigate how this affects the threshold for enhanced spreading.

Write $\bbR_+=(0,+\infty)$. We denote points in the plane by $X=(x,y)$ and the origin by $0$.
The road $\Gamma=\{y=0\}$ separates the fields $\bH_\pm=\{X:\pm y>0\}$.
The population density $u$ satisfies
\begin{equation}\label{dbc}
\begin{cases}
 u_t-\Delta u=u(1-u), & y\ne0,\quad t\in\bbR_+,\\
 \db{u}=0,\quad \alpha u_t-a u_{xx}=\mu u_y^+-\nu u_y^-, & y=0,\quad t\in\bbR_+,\\
 u(X,0)=u_0(X), & X\in\bbR^2,
\end{cases}
\end{equation}
where $a,\alpha,\mu,\nu>0$ and the jump at $y=0$ is denoted by 
\[
 \db{f}=f^+-f^-,
\]
with $f^\pm=f(x,0\pm,t)$. Both derivatives $u_y^\pm$ are taken in the direction of increasing $y$, and $u(x,0,t)$ is the common trace of $u$ on the road. The road stores mass $\alpha u$ per unit length, has tangential conductivity $a$ and receives the net flux $\mu u_y^+-\nu u_y^-$ from the two fields. Its diffusivity is $D_{\rm r}=a/\alpha$. In both fields the diffusivity and the linearized growth rate are normalized to one. There is no reaction on the road.

To motivate \eqref{dbc}, consider a thin road $0<y<\delta$. Let $u$ satisfy the field equation for $y<0$ and $y>\delta$, and let $U$ inside the road satisfy
\[
 \rho U_t=kU_{xx}+hU_{yy}.
\]
Here $\rho$ is the storage capacity per unit area, and $k$ and $h$ are the tangential and normal conductivities, respectively. These positive constants may depend on $\delta$. Adapting the transmission conditions of Li, Su, Wang, and Wang \cite[Eq.~(1.7)]{Li2021}, we use the field weights $\mu$ and $\nu$ from Section~\ref{app:parabolic} of the Appendix and impose the following conditions at the two faces of the road,
\begin{align*}
 u=U,\quad \mu u_y&=hU_y,\quad y=\delta,\\
 u=U,\quad \nu u_y&=hU_y,\quad y=0.
\end{align*}
Writing $\overline U(x,t)=\delta^{-1}\int_0^\delta U(x,y,t)\dd y$ for the average, we integrate across the road to obtain
\[
 \delta\rho\,\partial_t\overline U-\delta k\,\partial_{xx}\overline U
 =\mu u_y(x,\delta+,t)-\nu u_y(x,0-,t).
\]
Suppose $\delta\rho\to\alpha$ and $\delta k\to a$ as $\delta\to0$. If $U$ converges uniformly across the layer to the common trace $u(x,0,t)$ and the normal fluxes converge, this balance formally gives the road equation in \eqref{dbc}. The mass per unit length $\delta\rho\,\overline U$ tends to $\alpha u(x,0,t)$, and the tangential diffusivity $k/\rho$ tends to $D_{\rm r}=a/\alpha$.

We use the Hamilton--Jacobi approach to front propagation developed by Evans and Souganidis \cite{Evans1989} following earlier work of Evans and Ishii \cite{Evans1985}. For reaction--diffusion systems, see Barles, Evans, and Souganidis \cite{Barles1990}.

This approach is particularly useful for determining how the decay of the initial data affects spreading speeds. Liu, Liu, and Lam \cite{Liu2020,LiuLamTails2021} used it to study the propagation of multiple fronts in Lotka--Volterra competition systems and derived explicit speed formulas for exponentially decaying initial data. Tao, Li, and Sun \cite{Tao2025} determined how the initial decay rate selects the interface speed in a neural field equation.

For Fisher--KPP equations in shifting habitats, Lam and Yu \cite{LamYu2022} characterized the spreading speed through a Hamilton--Jacobi equation in the variable $x/t$. For the corresponding problem with nonlocal dispersal, Tao, Li, Ruan, and Xu \cite{TaoLiRuanXu2026} obtained a complete classification of linear spreading speeds. In the case of a nonmonotone growth profile, Lam, Nadin, and Yu \cite{LamNadinYu2025} showed that the limiting Hamilton--Jacobi equation can involve a junction condition whose flux limiter depends on a generalized principal eigenvalue associated with the growth profile.

In the coupled road--field model of Berestycki, Roquejoffre, and Rossi, the junction condition arises from exchange between the road and the field. Henderson and Lam \cite{Henderson2026} derived the effective road Hamiltonian and characterized the front in terms of optimal paths. In \cite{HuangPartI}, the first author applied the Hamilton--Jacobi approach to the model of Li and Wang \cite{Li2017}.

To illustrate the advantages of the Hamilton--Jacobi approach, we study how road storage, diffusion along the road, and the decay of the initial data interact to determine spreading speeds in different directions. In particular, we ask how road storage affects the time available for growth along an optimal path.

Throughout this paper, we assume that $u_0$ is continuous, bounded, nonnegative and not identically zero. We consider two cases. Either $u_0$ has compact support or it decays like $e^{-\varpi|x|}$ along the road for some $\varpi>0$ and vanishes outside a horizontal strip, as specified in \eqref{eq:tails}.

For the Fisher--KPP equation in the whole space, Alfaro and Ducrot \cite{AlfaroDucrot2012} obtained the minimal normal speed $2$ for compactly supported data and certain rapidly decaying perturbations. For exponential tails with decay rate $\lambda\in(0,1)$ measured in terms of the distance to the initial interface, they obtained the normal speed $\lambda+1/\lambda$ \cite{AlfaroDucrot2011}. Ninomiya and Yanagida \cite{NinomiyaYanagida2019} studied self-similar expansion for Lipschitz initial phases with direction-dependent decay rates.

For the strip data in \eqref{eq:tails}, we ask in which directions the exponential tail increases the spreading speed relative to compactly supported data. We begin by deriving the Hamiltonian associated with the dynamic condition in \eqref{dbc}.

\subsection{The Hamilton--Jacobi problem and the flux limiter}

We introduce the rescaled density $u^\e$ and its logarithmic phase $v^\e$ by
\begin{equation}\label{eq:scale}
 u^\e(X,t)=u(X/\e,t/\e),\quad v^\e(X,t)=-\e\log u^\e(X,t).
\end{equation}
Formally, substitution in \eqref{dbc} gives, for $t>0$,
\begin{equation}\label{dbc2}
\begin{cases}
 v^\e_t-\e\Delta v^\e+|\nabla v^\e|^2+1=u^\e,&y\ne0,\\
 \alpha v^\e_t-a\e v^\e_{xx}+a(v^\e_x)^2
       =\mu(v^\e_y)^+-\nu(v^\e_y)^-, &y=0 .
\end{cases}
\end{equation}
Since $u^\e=\exp(-v^\e/\e)$, the right hand side of the field equation tends to zero wherever $v^\e$ has a strictly positive lower bound. We are thus led to the following obstacle problem for the limiting phase $v$
\begin{equation}\label{dbc3}
\begin{cases}
 \min\{v_t+1+|\nabla v|^2,v\}=0,&y\ne0,\\
 \db{v}=0,\quad \alpha v_t+B[v]=0,&y=0,
\end{cases}
\end{equation}
where the spatial boundary operator is given by
\[
 B[v]:=av_x^2-\mu v_y^++\nu v_y^-.
\]
As we shall prove in Section~\ref{sec:boxes}, $u^\e\to0$ locally uniformly in $\{v>0\}$ and $u^\e\to1$ locally uniformly in the interior of $\{v=0\}$. Thus the spreading speed along each ray is the distance from the origin to the boundary of $\{X:v(X,1)=0\}$ along that ray.

We interpret \eqref{dbc3} in the viscosity sense of Definition~\ref{viscosity-def}. Viewing the two half-planes as branches of a junction, we use the flux-limited formulation of Imbert and Monneau \cite{Imbert2017b} to prove comparison.

Let $H(p,q)=1+p^2+q^2$ be the field Hamiltonian, where $p$ and $q$
are the tangential and normal momenta, respectively. The flux limiter
$\Hr(p)$ serves as the effective Hamiltonian on the road. In
Section~\ref{sec:road-hamiltonian} we derive it from $H$ and the
dynamic boundary condition in \eqref{dbc3}. Setting
\[
 m=\mu+\nu,\quad b=\frac{a}{m},\quad \beta=\frac{\alpha}{m},
\]
we obtain
\begin{subequations}\label{eq:A}
\begin{align}
 \Hr(p)&=1+p^2+\kappa(p)^2,\label{eq:road-energy}\\
 \kappa(p)+\beta\kappa(p)^2&=\pos{(b-\beta)p^2-\beta},\label{eq:kappa}
\end{align}
\end{subequations}
where $r_+=\max\{r,0\}$ and $\kappa(p)$ is the unique nonnegative
solution of \eqref{eq:kappa}. This equation singles out the critical
tangential momentum
\begin{equation}\label{eq:pc}
 p_c=\begin{cases}
 +\infty,& b\le\beta,\\
 \sqrt{\beta/(b-\beta)},& b>\beta.
 \end{cases}
\end{equation}
For $|p|\le p_c$, $\kappa(p)=0$ and hence $\Hr(p)=H(p,0)$.
For $|p|>p_c$, $\kappa(p)>0$ and $\Hr(p)>H(p,0)$.

For compactly supported initial data, Theorem~\ref{th:speed} gives
the horizontal spreading speed $R_0(0)$ in the same variational
form as in \cite{Henderson2026,HuangPartI},
\[
 R_0(0)=\min_{p>0}\frac{\Hr(p)}{p}
    =\min_{p>0}\frac{1+p^2+\kappa(p)^2}{p}.
\]
The quotient $H(p,0)/p=p+1/p$ attains its minimum value $2$ only at $p=1$. Thus $R_0(0)>2$ if and only if $\kappa(1)>0$, or equivalently $p_c<1$. By \eqref{eq:pc}, the road therefore enhances horizontal spreading precisely when $a>2\alpha$.

When the initial data decay exponentially along the road, the front can have a more intricate geometry. For $a>2\alpha$ and certain decay rates, a straight segment joins two curved portions of the front. To see how this geometry arises, we derive a Hopf--Lax formula for the limiting Hamilton--Jacobi problem. In Section~\ref{sec:shapes} we use this formula to compute the spreading speed in each direction and describe the entire front explicitly.

\subsection{The Hopf--Lax formula}
For $X=(x,y)\in\bbR^2$ and $t>0$, the least action from the origin to $X$ in time $t$ is
\begin{equation}\label{phi}
 J(X,t)=\min_{0\le s<t/\beta}
 \left\{\frac{x^2}{4(\sigma+bs)}+\frac{(|y|+s)^2}{4\sigma}-\sigma\right\},
\end{equation}
where $\sigma=t-\beta s$. In the optimal control problem of Section~\ref{sec:variational}, $s$ is the local time accumulated on the road and $\sigma$ is the effective time available for growth. Diffusion on the road contributes $bs$ to the quantity $\sigma+bs$ in the horizontal dispersal cost. When $\alpha=0$ and $\mu=\nu=1$, we have $\sigma=t$ and minimize over $s\ge0$. We then recover the action in \cite{HuangPartI} with road coefficient $a_{\mathrm W}=b=a/2$.

The two classes of initial data give rise to different initial costs in the Hopf--Lax formula. Under the rescaling \eqref{eq:scale}, the support of compactly supported data shrinks to the origin, whereas the strip in \eqref{eq:tails} shrinks to the road. Let $E$ denote the set on which the limiting initial cost $g$ is finite. For compactly supported data, $E=\{0\}$ and $g(0)=0$. For the exponential tails in \eqref{eq:tails}, $E=\Gamma$ and $g(\xi,0)=\varpi|\xi|$. Both costs satisfy the following assumption.

\begin{assumption}\label{hyp:initial-cost}
The set $E$ is a nonempty closed convex subset of $\Gamma$. The initial cost $g:E\to\overline{\bbR_+}$ is convex and Lipschitz on $E$ and has compact sublevel sets, i.e., the set $\{X\in E:g(X)\le c\}$ is compact for every $c\ge0$. We extend $g$ by $+\infty$ outside $E$.
\end{assumption}

Since $g$ is infinite outside $E$, we prescribe the initial cost through one-sided inequalities for subsolutions and supersolutions as in Definition~\ref{def:initial-cost}.

For $f:\bbR^n\to(-\infty,+\infty]$ finite at some point, we denote its convex conjugate by
\[
 f^*(p)=\sup_{\xi\in\bbR^n}\{p\cdot\xi-f(\xi)\},\quad p\in\bbR^n.
\]
Identifying $\Gamma$ with $\bbR$, we write $g^*$ for the conjugate of $g(\cdot,0)$.

\begin{theorem}[A Hopf--Lax formula for the Hamilton--Jacobi problem]\label{th:explicit} Under Assumption~\ref{hyp:initial-cost}, problem \eqref{dbc3} has a unique nonnegative continuous viscosity solution $v$ for $t>0$ with initial cost $g$. It is given by
\begin{equation}\label{eq:generalphase}
 v(X,t)=\max\{J_g(X,t),0\},
\end{equation}
where
\begin{align}
 J_g(X,t)
 &=\min_{(\xi,0)\in E}\{g(\xi,0)+J(x-\xi,y,t)\},\label{eq:generalaction}\\
 &=\max_{p\in\bbR,\,q\ge \kappa(p)}
       \{px+q|y|-tH(p,q)-g^*(p)\}.\label{eq:generaldual}
\end{align}
On the road \eqref{eq:generaldual} reduces to the one-dimensional Hopf formula
\[
 J_g(x,0,t)=\max_{p\in\bbR}\{px-t\Hr(p)-g^*(p)\}
           =(g^*+t\Hr)^*(x).
\]
\end{theorem}

Formula \eqref{eq:generalaction} minimizes the sum of the initial cost at $(\xi,0)$ and the least action from $(\xi,0)$ to $X$ in time $t$. The dual formula \eqref{eq:generaldual} separates the effects of the road and the initial decay. The road imposes the constraint $q\ge\kappa(p)$, while exponentially decaying initial data impose the additional constraint $|p|\le\varpi$. As we shall see in Section~\ref{sec:shapes}, the interplay between these two constraints determines the geometry of the spreading front.

\noindent\textbf{Organization of the paper.}\quad
We prove comparison for \eqref{dbc3} in Section~\ref{sec:phase} and establish Theorem~\ref{th:explicit} in Section~\ref{sec:paths}. In Section~\ref{sec:convergence}, the admissible momenta in the dual formula yield explicit subsolutions of \eqref{dbc2}. We use them to bound the phase from below and prove phase convergence and asymptotic spreading for both classes of data.

Section~\ref{sec:shapes} gives a common variational formula for directional speeds. For $a\le2\alpha$, the road leaves all speeds unchanged for both classes of data. Suppose now that $a>2\alpha$. The three critical decay rates $p_c<p_*<p^*<1$ in Theorem~\ref{th:rate-order} distinguish the four types of fronts in Figure~\ref{fig:tail-fronts} (Theorem~\ref{th:tail-shape}). The straight segment in \eqref{eq:tail-front} occurs precisely when $p_c<\varpi<p^*$ and joins two curved portions of the front when $p_*<\varpi<p^*$. For a fixed exponential tail, the road changes the front if and only if $\varpi>p_c$.

With the road present, we compare exponential tails with compactly supported data. By Remark~\ref{rem:horizontal-speed}, the horizontal speeds coincide if and only if $\varpi\ge p_*$. The entire fronts coincide if and only if $\varpi\ge p^*$. Thus for $p_*\le\varpi<p^*$, the tail increases the speed in some oblique directions but leaves the horizontal speed unchanged.

Section~\ref{sec:discussion} relates these two effects to the optimal path. Its starting point determines whether the tail increases the speed in a given direction, and its local time determines whether the road does. We explain why the front remains symmetric even when $\mu\ne\nu$ and recover the model in \cite{HuangPartI} as storage vanishes. Sections~\ref{app:comparison} and~\ref{app:parabolic} of the Appendix complete the comparison argument and establish the parabolic estimates, respectively.

\section{The Hamilton--Jacobi problem}\label{sec:phase}

We first formulate the viscosity inequalities for positive times and specify how the initial cost is attained. We then derive the effective road Hamiltonian from the relaxed boundary condition and use it to compare subsolutions and supersolutions.

\subsection{Viscosity solutions and the initial trace}\label{sec:viscosity}

\begin{definition}\label{viscosity-def}
Let $\mathcal C^1$ denote the class of continuous functions $\phi$
on $\bbR^2\times\bbR_+$ whose restrictions to
$\overline{\bH_\pm}\times\bbR_+$ are $C^1$. On $\Gamma$ we write
$\nabla^\pm\phi=(\phi_x,\phi_y^\pm)$ for the spatial gradients
taken from the two half-planes. Recall that
\begin{align*}
 H(\nabla\phi)=1+|\nabla\phi|^2,\quad B[\phi]=a\phi_x^2-\mu\phi_y^++\nu\phi_y^-.
\end{align*}
In the following tests, $\phi\in\mathcal C^1$ and all derivatives
are evaluated at $(X,t)$.
\begin{enumerate}
\item An upper semicontinuous function $v$ is a viscosity subsolution
of \eqref{dbc3} if, whenever $v-\phi$ attains a local maximum at
$(X,t)$ with $v(X,t)>0$, we have $\phi_t+H(\nabla\phi)\le0$
in the field and
\begin{equation}\label{eq:weak}
 \min\{\phi_t+H(\nabla^+\phi),\phi_t+H(\nabla^-\phi),\alpha\phi_t+B[\phi]\}\le0
\end{equation}
on the road.
\item A nonnegative lower semicontinuous function $v$ is a viscosity
supersolution if, whenever $v-\phi$ attains a local minimum at
$(X,t)$, we have $\phi_t+H(\nabla\phi)\ge0$ in the field and
\[
 \max\{\phi_t+H(\nabla^+\phi),\phi_t+H(\nabla^-\phi),\alpha\phi_t+B[\phi]\}\ge0
\]
on the road.
\item A viscosity solution is both a viscosity subsolution and a viscosity supersolution.
\end{enumerate}
\end{definition}

\begin{definition}[Initial cost]\label{def:initial-cost}
Let $E$ be a nonempty closed subset of $\Gamma$ and let $g:E\to\overline{\bbR_+}$ be Lipschitz on $E$ with compact sublevel sets. Denote by $\widetilde g$ its extension by $+\infty$ off $E$. We prescribe the initial cost $g$ by requiring \eqref{eq:subtrace} for a viscosity subsolution $\underline v$ of \eqref{dbc3} and \eqref{eq:supertrace} for a viscosity supersolution $\overline v$, where
\begin{subequations}\label{eq:costtrace}
\begin{align}
 \underline v(X,t)&\le g(X),\quad X\in E,\quad t\in\bbR_+,\label{eq:subtrace}\\
 \liminf_{\substack{(Y,\tau)\to(X,0)\\\tau>0}}\overline v(Y,\tau)
 &\ge\widetilde g(X),\quad X\in\bbR^2.\label{eq:supertrace}
\end{align}
\end{subequations}
A viscosity solution $v$ has initial cost $g$ if it satisfies both inequalities with $\underline v=\overline v=v$.
\end{definition}

\begin{remark}\label{rem:initial-trace}
For a solution $v$ with initial cost $g$, \eqref{eq:costtrace} implies
that $v(X,t)\to g(X)$ as $t\to0$ for each $X\in E$.
We require the upper bound \eqref{eq:subtrace} at every positive time
so that, for each $\tau>0$, the shifted subsolution $\underline v(X,t+\tau)$
lies below $g$ on $E$ at $t=0$. This is the starting point of the
comparison argument in Corollary~\ref{co:shift}.

For example, take $E=\{0\}$ and $g(0)=0$. Then \eqref{eq:costtrace}
gives $v(0,t)=0$ for all $t>0$, while $v(Y,\tau)\to+\infty$ as
$(Y,\tau)\to(X,0)$ for every $X\ne0$, including points on the road.
This singular initial trace arises from compactly supported population
densities under the rescaling \eqref{eq:scale}, as we show in
Section~\ref{sec:convergence}.
\end{remark}

\subsection{The effective road Hamiltonian}\label{sec:road-hamiltonian}

We now compute the effective Hamiltonian $\Hr$ on the road from the field Hamiltonian $H$ and the dynamic boundary condition $\alpha v_t+B[v]=0$. For a test function $\phi\in\mathcal C^1$ and $X\in\Gamma$, we write
\[
 \lambda=-\phi_t,\quad p=\phi_x,\quad p_1=\phi_y^+,\quad p_2=-\phi_y^-.
\]
Thus $p_1$ and $p_2$ are the normal derivatives pointing into $\bH_+$ and $\bH_-$, respectively, and
\[
 B[\phi]=B(p,p_1,p_2)=ap^2-\mu p_1-\nu p_2.
\]
For fixed $p$, the effective flux limiter of Imbert and Nguyen \cite[Definition~1.7 and Proposition~4.1]{Imbert2017c} is the least energy $\lambda$ for which some pair of normal slopes satisfies
\[
 \begin{cases}
  H(p,p_i)\le\lambda,\quad i=1,2,\\
  B(p,p_1,p_2)\le\alpha\lambda.
 \end{cases}
\]
The field inequalities require $\lambda\ge1+p^2$ and $|p_i|\le\sqrt{\lambda-1-p^2}$. Since $\mu,\nu>0$, the road operator decreases in each slope. Hence, among all such pairs, $p_1=p_2=\sqrt{\lambda-1-p^2}$ minimizes $B[\phi]$. Dividing the road inequality by $m$ gives
\[
 \Hr(p)=\min\{\lambda\ge1+p^2:bp^2-\beta\lambda\le\sqrt{\lambda-1-p^2}\}.
\]
Set $\kappa(p)=\sqrt{\Hr(p)-1-p^2}$. If $bp^2\le\beta(1+p^2)$,
then $\lambda=1+p^2$ satisfies the road inequality, so $\kappa(p)=0$.
If $bp^2>\beta(1+p^2)$, then $\Hr(p)>1+p^2$. The road inequality
must hold with equality at the minimum, since otherwise we could
decrease $\lambda$ slightly by continuity. Thus
\[
 bp^2-\beta\Hr(p)=\sqrt{\Hr(p)-1-p^2}=\kappa(p).
\]
Substituting $\Hr(p)=1+p^2+\kappa(p)^2$ gives
\[
 \kappa(p)+\beta\kappa(p)^2=(b-\beta)p^2-\beta.
\]
Combining the two cases yields \eqref{eq:kappa}.

\begin{lemma}[Properties of the effective road Hamiltonian]\label{le:road-properties}
Let $p\in\bbR$ and $q\ge0$.
\begin{enumerate}[label=\textup{(\roman*)},leftmargin=*,nosep]
\item\label{road:threshold} We have
\begin{align*}
 \kappa(p)=0&\iff |p|\le p_c\iff \Hr(p)=H(p,0),\\
 \kappa(p)>0&\iff |p|>p_c\iff \Hr(p)>H(p,0).
\end{align*}
The function $\kappa$ is continuous and even on $\bbR$ and nondecreasing on $[0,+\infty)$.
If $p_c<+\infty$, it is strictly increasing on $[p_c,+\infty)$.
\item\label{road:admissibility} We have
\[
 q\ge\kappa(p)\iff H(p,q)\ge\Hr(p)\iff q+\beta H(p,q)\ge bp^2.
\]
\item\label{road:equality} If $q>0$, then
\[
 q=\kappa(p)\iff H(p,q)=\Hr(p)\iff q+\beta H(p,q)=bp^2.
\]
\end{enumerate}
\end{lemma}
\begin{proof}
Part~\ref{road:threshold} follows from \eqref{eq:A} and \eqref{eq:pc},
since $r\mapsto r+\beta r^2$ has a continuous, strictly increasing inverse on $[0,+\infty)$.
For the other two parts, observe that
\[
 H(p,q)-\Hr(p)=q^2-\kappa(p)^2.
\]
By \eqref{eq:kappa}, $q\ge\kappa(p)$ if and only if
$q+\beta q^2\ge\pos{(b-\beta)p^2-\beta}$. Since $q+\beta q^2\ge0$,
we may drop the positive part on the right, giving
$q+\beta H(p,q)\ge bp^2$. If $q>0$, then $q+\beta q^2>0$,
so the same argument applies to equality.
\end{proof}

The following representation of $\Hr$ as a maximum of quadratic functions will also be used to compute the road Lagrangian in Section~\ref{sec:variational}.

\begin{lemma}\label{le:ham}
The function $\Hr$ is even, continuously differentiable and strictly convex. It satisfies
\begin{equation}\label{eq:dual}
 \Hr(p)=\max_{\ell\ge0}\left\{
 \frac{1+(1+b\ell)p^2}{1+\beta\ell}-\frac{\ell^2}{4(1+\beta \ell)}\right\}.
\end{equation}
The unique maximizer is $\ell=2\kappa(p)$.
\end{lemma}
\begin{proof}
Fix $p$ and set $\lambda=\Hr(p)$. By \eqref{eq:A},
$\kappa(p)=\pos{bp^2-\beta\lambda}$. Hence
\[
 \lambda-1-p^2=\kappa(p)^2
 =\max_{\ell\ge0}\left\{(bp^2-\beta\lambda)\ell-\frac{\ell^2}{4}\right\},
\]
with unique maximizer $\ell=2\kappa(p)$.
For each $\ell\ge0$, rearranging the resulting inequality gives
\[
 \lambda(1+\beta\ell)\ge 1+(1+b\ell)p^2-\frac{\ell^2}{4}.
\]
Dividing by $1+\beta\ell>0$ preserves the equality condition and
proves \eqref{eq:dual}.

Each quadratic in \eqref{eq:dual} is even and its coefficient of $p^2$ is bounded below by $\min\{1,b/\beta\}>0$, uniformly in $\ell$. Hence $\Hr$ is even and strictly convex. Where $\kappa>0$, differentiating \eqref{eq:kappa} gives $\kappa'=2(b-\beta)p/(1+2\beta\kappa)$. Thus the derivative of $\kappa^2$ tends to zero as $\kappa$ tends to zero, and \eqref{eq:road-energy} gives $\Hr\in C^1(\bbR)$.
\end{proof}

\subsection{Flux-limited formulation and comparison}\label{sec:flux}

We introduce flux-limited solutions and show that they are equivalent to the viscosity solutions of Definition~\ref{viscosity-def}. This allows us to apply the comparison argument of Imbert and Monneau \cite{Imbert2017b}. We then adapt the comparison principle to the singular initial traces of Definition~\ref{def:initial-cost}.

With $A=\Hr$ as the flux limiter, the junction Hamiltonian is
\begin{equation}\label{eq:flux}
 F_A(p,p_1,p_2)=\max\{\Hr(p),H_1^-(p,p_1),H_2^-(p,p_2)\}.
\end{equation}
Here $H_i^-(p,p_i)=H(p,\min\{p_i,0\})$ is the nonincreasing part
of the field Hamiltonian in the normal momentum on branch $i$.

\begin{definition}[Flux-limited solutions]\label{def:flux}
In the following tests, $\phi\in\mathcal C^1$ and all derivatives are evaluated at $(X,t)$.
\begin{enumerate}
\item An upper semicontinuous function $v$ is a flux-limited subsolution of \eqref{dbc3} if, whenever $v-\phi$ attains a local maximum at $(X,t)$ with $v(X,t)>0$, we have $\phi_t+H(\nabla\phi)\le0$ in the field and
\[
 \phi_t+F_A(\phi_x,\phi_y^+,-\phi_y^-)\le0
\]
on the road.
\item A nonnegative lower semicontinuous function $v$ is a flux-limited supersolution if, whenever $v-\phi$ attains a local minimum at $(X,t)$, we have $\phi_t+H(\nabla\phi)\ge0$ in the field and
\[
 \phi_t+F_A(\phi_x,\phi_y^+,-\phi_y^-)\ge0
\]
on the road.

\item A flux-limited solution is both a flux-limited subsolution and a flux-limited supersolution.
\end{enumerate}
\end{definition}

\begin{lemma}[Equivalence of the two formulations]\label{le:convert}
A function is a viscosity subsolution (resp. supersolution) in the sense of Definition~\ref{viscosity-def} if and only if it is a flux-limited subsolution (resp. supersolution) in the sense of Definition~\ref{def:flux}.
\end{lemma}

The proof in Section~\ref{app:comparison} of the Appendix applies the equivalence theorem of Imbert and Monneau \cite[Theorem~A.14]{Imbert2017b} after removing the obstacle locally and verifying the trace condition on each branch.

We first state the comparison principle for ordered initial traces.

\begin{proposition}[Comparison principle]\label{pr:comp}
Let $\underline v$ and $\overline v$ be a viscosity subsolution and a viscosity supersolution of \eqref{dbc3}, respectively. Assume that $\underline v$ is bounded above and that there exists a bounded Lipschitz function $g_0:\bbR^2\to\bbR$ such that
\[
 \limsup_{\substack{(Y,\tau)\to(X,0)\\\tau>0}}\underline v(Y,\tau)
 \le g_0(X)\le
 \liminf_{\substack{(Y,\tau)\to(X,0)\\\tau>0}}\overline v(Y,\tau),
 \quad X\in\bbR^2.
\]
Then $\underline v(X,t)\le\overline v(X,t)$ for all $X\in\bbR^2$ and $t>0$.
\end{proposition}
\begin{proof}
Set $\underline v(X,0)=\overline v(X,0)=g_0(X)$. The trace inequalities preserve upper and lower semicontinuity, respectively. By Lemma~\ref{le:convert}, we can use the flux-limited formulation. The field Hamiltonian is convex and coercive, and Lemma~\ref{le:ham} gives a continuous convex limiter $\Hr(p)\ge H(p,0)=1+p^2$. The initial datum is uniformly continuous, and the upper bound on $\underline v$ and nonnegativity of $\overline v$ imply the one-sided growth bounds in \cite[Theorem~1.3]{Imbert2017b}.

We follow the proof of that theorem. At a positive maximum of the penalized difference, $\underline v>0$ since $\overline v\ge0$ and the penalties are nonnegative. Hence the obstacle is inactive and the same comparison argument applies, as in \cite[Proposition~2.2]{HuangPartI}.
\end{proof}

For the initial costs of Definition~\ref{def:initial-cost}, the subsolution may be unbounded above, and \eqref{eq:subtrace} controls its values only on $E$. A time shift and a truncation allow us to apply Proposition~\ref{pr:comp} in this setting. The argument in Section~\ref{app:comparison} of the Appendix requires no convexity of $E$ or $g$.

\begin{corollary}[Comparison after a time shift]\label{co:shift}
Let $E$ and $g$ be as in Definition~\ref{def:initial-cost}. Let $\underline v$ be a viscosity subsolution of \eqref{dbc3} satisfying \eqref{eq:subtrace} and $\overline v$ a viscosity supersolution satisfying \eqref{eq:supertrace}. Then $\underline v(X,t+\tau)\le\overline v(X,t)$ for all $X\in\bbR^2$ and $t,\tau>0$.
\end{corollary}

\section{Variational representation and effective time}\label{sec:paths}

In this section we prove Theorem~\ref{th:explicit}. We first use the effective road Hamiltonian $\Hr$ to formulate a variational problem for paths from the origin to $X$ in time $t$. We show that its minimum is $J(X,t)$ in \eqref{phi}, determine the minimizing path and derive a dual formula for $J$. Horizontal translation then allows us to include the initial cost $g$ on the road.

\subsection{The optimal control problem and effective time}\label{sec:variational}

We derive \eqref{phi} from the optimal control formulation associated with the flux-limited condition \eqref{eq:flux}. For junctions, Imbert and Monneau \cite[Theorem~6.4]{Imbert2017a} showed that the value function of their control problem is a flux-limited solution. Following Henderson and Lam \cite[Eqs.~(1.25)--(1.27)]{Henderson2026} and \cite[Eq.~(4.4)]{HuangPartI}, we assign separate running costs to motion in the field and along the road. Our aim is to recover the running cost in the absence of storage by a change of time variable, so that the storage coefficient $\alpha$ enters only through the time constraint.

The field and road Lagrangians are the convex conjugates of $H$ and $\Hr$, respectively.
\[
 L(w)=\frac{|w|^2}{4}-1,\quad w\in\bbR^2,\qquad
 L_{\mathrm r}(w)=\max_{p\in\bbR}\{pw-\Hr(p)\},\quad w\in\bbR.
\]
Fix $X=(x,y)\in\bbR^2$ and $t>0$. In physical time $r\in[0,t]$,
we consider the minimum cost of reaching $X$ from the origin,
\begin{equation}\label{eq:flux-action}
 \inf_{\widehat\gamma}\int_0^t
 \left[
 \dso_{\{\widehat\gamma_2\ne0\}}L(\dot{\widehat\gamma})
 +\dso_{\{\widehat\gamma_2=0\}}L_{\mathrm r}(\dot{\widehat\gamma}_1)
 \right]\dd r.
\end{equation}
The infimum is over absolutely continuous paths
$\widehat\gamma:[0,t]\to\bbR^2$ with $\widehat\gamma(0)=0$ and
$\widehat\gamma(t)=X$. Along the road $\dot{\widehat\gamma}_2=0$
almost everywhere, so only the horizontal velocity enters the road cost.

\smallskip\noindent\textbf{The road Lagrangian.}
For a prescribed horizontal velocity $w$ in physical time, we claim that
\begin{equation}\label{eq:road-lagrangian}
 L_{\mathrm r}(w)=\min_{\ell\ge0}
 \frac{1}{1+\beta\ell}
 \left\{\frac{\big((1+\beta\ell)w\big)^2}{4(1+b\ell)}
        +\frac{\ell^2}{4}-1\right\}.
\end{equation}
For fixed $\ell$, let $H_\ell(p)$ denote the quadratic in \eqref{eq:dual}. Its convex conjugate $H_\ell^*(w)$ is the expression minimized in \eqref{eq:road-lagrangian}. Take $p=(\Hr')^{-1}(w)$, which is well defined by strict convexity and superlinear growth. Then
\[
 L_{\mathrm r}(w)=pw-\Hr(p)\le pw-H_\ell(p)\le H_\ell^*(w).
\]
By Lemma~\ref{le:ham}, equality in the first inequality holds precisely when $\ell=2\kappa(p)$. Then $\Hr-H_\ell$ attains its minimum at $p$, so $H_\ell'(p)=\Hr'(p)=w$ and the second inequality is also an equality. This proves \eqref{eq:road-lagrangian}, with a unique minimizing rate $2\kappa((\Hr')^{-1}(w))$ that depends continuously on $w$.

\smallskip\noindent\textbf{Effective time.}
Inspired by Barles, Ishii and Mitake \cite[Eqs.~(4.14)--(4.15)]{Barles2012}, we assign to each nonnegative control $\ell\in L^1(0,t)$ an effective time $\sigma=\sigma(\ell)\in(0,t]$ determined by
\begin{equation}\label{eq:effective-time}
 t=\int_0^\sigma(1+\beta\ell(\tau))\dd\tau.
\end{equation}
Indeed, define the accumulated control $\Lambda$ and the physical time $T$ by
\begin{equation}\label{eq:clock}
 \Lambda(\tau)=\int_0^\tau\ell(u)\dd u,\quad
 T(\tau)=\tau+\beta\Lambda(\tau),\quad 0\le\tau\le t.
\end{equation}
Since $T(0)=0$, $T(t)\ge t$ and $T'=1+\beta\ell\ge1$ almost everywhere, \eqref{eq:effective-time} has the unique solution $\sigma=T^{-1}(t)$. Writing $s=\Lambda(\sigma)$ gives $\sigma=t-\beta s$.

\smallskip\noindent\textbf{The equivalent control problem.}
Let $\mathcal U(X,t)$ be the set of pairs $(\gamma,\ell)$ satisfying the following conditions.
\begin{enumerate}
\item The control $\ell\in L^1(0,t)$ is nonnegative and determines $\sigma=\sigma(\ell)$ by \eqref{eq:effective-time}. We require $\ell=0$ almost everywhere on $(\sigma,t)$.
\item The path $\gamma:[0,\sigma]\to\bbR^2$ is absolutely continuous, with $\gamma(0)=0$ and $\gamma(\sigma)=X$.
\item We have $\ell(\tau)=0$ for almost every $\tau\in[0,\sigma]$ such that $\gamma_2(\tau)\ne0$.
\end{enumerate}

Under the change of variables $r=T(\tau)$, the physical path $\widehat\gamma$ is given by $\widehat\gamma(T(\tau))=\gamma(\tau)$. Writing $\ell=\ell(\tau)$, we have
\[
 \dd r=(1+\beta\ell)\dd\tau,\quad
 (1+\beta\ell)\dot{\widehat\gamma}(r)=\dot\gamma(\tau)\ \text{a.e.}.
\]
In the field $\ell=0$, so the running cost is unchanged. On the road,
the expression minimized in \eqref{eq:road-lagrangian} becomes
\begin{align*}
 H_\ell^*(\dot{\widehat\gamma}_1(r))\dd r
 &=\frac{1}{1+\beta\ell}
 \left\{\frac{\big((1+\beta\ell)\dot{\widehat\gamma}_1(r)\big)^2}{4(1+b\ell)}
       +\frac{\ell^2}{4}-1\right\}(1+\beta\ell)\dd\tau\\
 &=\left\{\frac{\dot\gamma_1^2}{4(1+b\ell)}
          +\frac{\ell^2}{4}-1\right\}\dd\tau.
\end{align*}
Since $\dot\gamma_2=0$ almost everywhere on the road, we obtain
\begin{align}
 \mathcal A(\gamma,\ell)
 &=\int_0^\sigma\left[
 \dso_{\{\gamma_2\ne0\}}L(\dot\gamma)
 +\dso_{\{\gamma_2=0\}}\left(\frac{\dot\gamma_1^2}{4(1+b\ell)}
 +\frac{\ell^2}{4}-1\right)\right]\dd\tau\notag\\
 &=\int_0^\sigma\left(\frac{\dot\gamma_1^2}{4(1+b\ell)}
       +\frac{(|\dot\gamma_2|+\ell)^2}{4}-1\right)\dd\tau.\label{eq:action}
\end{align}
The integrand is exactly that in \cite[Eq.~(4.2)]{HuangPartI}
with $b$ in place of $a_{\mathrm W}$. The storage term changes the duration of integration from $t$ to $\sigma=t-\beta s$. We allow $\mathcal A$ to take the value $+\infty$. 

We claim that the value of \eqref{eq:flux-action} is
\[
 \inf_{(\gamma,\ell)\in\mathcal U(X,t)}\mathcal A(\gamma,\ell).
\]
Indeed, $T'\ge1$ almost everywhere, so $T^{-1}$ is Lipschitz and $\widehat\gamma=\gamma\circ T^{-1}$ is absolutely continuous. Since $L_{\mathrm r}\le H_\ell^*$ for every $\ell\ge0$, the cost of $\widehat\gamma$ in \eqref{eq:flux-action} is at most $\mathcal A(\gamma,\ell)$.

Conversely, for a physical path $\widehat\gamma$ of finite cost, choose the measurable minimizing rate $\widehat\ell(r)$ in \eqref{eq:road-lagrangian} with $w=\dot{\widehat\gamma}_1(r)$ on the road and set $\widehat\ell=0$ in the field. Put
\[
 \tau(r)=\int_0^r\frac{1}{1+\beta\widehat\ell(u)}\dd u,\quad
 \sigma=\tau(t).
\]
Since $\tau$ is absolutely continuous with positive derivative almost everywhere, its inverse $T$ is absolutely continuous. With $\ell=\widehat\ell\circ T$ and $\gamma=\widehat\gamma\circ T$, we have $T'=1+\beta\ell$ almost everywhere and $T(\sigma)=t$. The preceding change of variables now gives equality of the costs. Since $\int_0^\sigma\ell\dd\tau=(t-\sigma)/\beta$, extending $\ell$ by zero to $(\sigma,t]$ gives a control in $L^1(0,t)$ with $\sigma(\ell)=\sigma$. Thus $(\gamma,\ell)$ is admissible and the two infima agree.

\subsection{The explicit action and optimal paths}

We first fix the accumulated control $s=\Lambda(\sigma)$. Then the
effective time $\sigma=t-\beta s$ is fixed, and \eqref{eq:action}
reduces to the action in \cite{HuangPartI} with travel time $\sigma$ and road
coefficient $b$. For $0\le s<t/\beta$, set
\begin{equation}\label{eq:fixed-action}
 J^s(X,t)=\frac{x^2}{4(\sigma+bs)}+\frac{(|y|+s)^2}{4\sigma}-\sigma,
 \quad \sigma=t-\beta s.
\end{equation}

\begin{theorem}[Value and minimizing path]\label{th:path}
Let $X=(x,y)\in\bbR^2$ and $t>0$. Then
\[
 \min_{(\gamma,\ell)\in\mathcal U(X,t)}\mathcal A(\gamma,\ell)
 =\min_{0\le s<t/\beta}J^s(X,t)=J(X,t).
\]
There exists a unique minimizer $s^*\in[0,t/\beta)$ in \eqref{phi}. Set $\sigma^*=t-\beta s^*$. The minimizing pair $(\gamma,\ell)$ is unique up to equality of $\ell$ almost everywhere.

\begin{enumerate}[label=\textup{(\roman*)},leftmargin=*,nosep]
\item\label{path:straight} If $s^*=0$, then $\ell=0$ a.e. and $\gamma(\tau)=\tau X/t$ for $0\le\tau\le t$.

\item\label{path:road} If $s^*>0$, set
\[
 c=\frac{|y|+s^*}{\sigma^*},\quad \tau_0=\frac{s^*}{c}.
\]
Then, for $0\le\tau\le\sigma^*$,
\begin{align}
 \ell(\tau)&=c\,\dso_{[0,\tau_0]}(\tau),\notag\\
 \gamma_1(\tau)&=x\frac{\tau+b\Lambda(\tau)}{\sigma^*+bs^*},\quad
 \gamma_2(\tau)=\operatorname{sgn}(y)c(\tau-\tau_0)_+.\label{eq:path}
\end{align}
The path reaches $(x_0,0)$ along the road at effective time $\tau_0$, where $x_0=x(\tau_0+bs^*)/(\sigma^*+bs^*)$. If $y\ne0$, it then travels straight to $X$ in the field. If $y=0$, it stays on the road throughout.
\end{enumerate}
\end{theorem}

Before proving Theorem~\ref{th:path}, we characterize the minimizer
$s^*$ and compute the derivatives of $J$ used in Section~\ref{sec:compact}.

Both $J$ and $s^*$ are even in $x$ and $y$ separately. We therefore regard them as functions of $(x,z,t)$ with $z=|y|$. At $z=0$, derivatives with respect to $z$ are taken from the right.

\begin{lemma}\label{le:varphi}
For each $X=(x,y)\in\bbR^2$ and $t>0$, the function $s\mapsto J^s(X,t)$ is strictly convex on $[0,t/\beta)$ and attains its minimum at a unique $s^*=s^*(X,t)$. Set $\sigma^*=t-\beta s^*$.

\begin{enumerate}[label=\textup{(\roman*)},leftmargin=*,nosep]
\item\label{min:positive} We have $s^*>0$ if and only if
\begin{equation}\label{eq:activation}
 (b-\beta)x^2>2t|y|+\beta y^2+4\beta t^2.
\end{equation}
In particular, $s^*\equiv0$ if $b\le\beta$.

\item\label{min:regularity} Both $s^*$ and $J$ are continuous
and homogeneous of degree one in $(X,t)$. For each $t>0$, $J(\cdot,t)$ is convex.
Where $s^*>0$, $s^*(x,z,t)$ is smooth and satisfies
\begin{equation}\label{eq:s-monotonicity}
 \partial_x s^*>0,\quad \partial_z s^*<0,\quad x>0.
\end{equation}

\item\label{min:gradient} On each closed branch, $J$ is continuously differentiable for $t>0$, with
\begin{equation}\label{eq:grad}
 J_x=p=\frac{x}{2(\sigma^*+bs^*)},\quad J_z=q=\frac{z+s^*}{2\sigma^*},
 \quad J_t=-H(p,q).
\end{equation}
The first-order optimality condition is
\begin{align}
 \left.\partial_s J^s\right|_{s=s^*}
 =q+\beta H(p,q)-bp^2&\ge 0,\notag\\
 s^*\big(q+\beta H(p,q)-bp^2\big)&=0.\label{eq:stat}
\end{align}
On the road $q=\kappa(p)$.
\end{enumerate}
\end{lemma}
\begin{proof}
Write $z=|y|$, $\sigma=t-\beta s$, $p=x/(2(\sigma+bs))$ and
$q=(z+s)/(2\sigma)$. By \eqref{eq:fixed-action},
\begin{align*}
 \partial_s J^s&=q+\beta H(p,q)-bp^2,\\
 \partial_{ss}J^s&=\frac{(1+2\beta q)^2}{2\sigma}
 +\frac{2(b-\beta)^2p^2}{\sigma+bs}>0.
\end{align*}
Since $J^s\ge s^2/(4\sigma)-t\to+\infty$ as $s\to(t/\beta)^-$
locally uniformly in $(X,t)$, the minimizer is unique and continuous.
The optimality conditions are \eqref{eq:stat}, and
$\partial_s J^s|_{s=0}<0$ gives exactly \eqref{eq:activation}.

Evenness and homogeneity follow from uniqueness and
\eqref{eq:fixed-action}. The latter is jointly convex in $(X,s)$
for fixed $t$, since $u^2/v$ is convex for $v>0$ and nondecreasing
in $u$ for $u\ge0$. Hence $J(\cdot,t)$ is convex. Where $s^*>0$,
the implicit function theorem gives smoothness in $(x,z,t)$ and,
with $K=\partial_{ss}J^s|_{s=s^*}$,
\[
 K\partial_x s^*=\frac{(b-\beta)x}{2(\sigma^*+bs^*)^2},\quad
 K\partial_z s^*=-\frac{t+\beta z}{2(\sigma^*)^2}.
\]
This proves \eqref{eq:s-monotonicity} since activation requires $b>\beta$.

For two nearby points in $(x,z,t)$, the increment of $J$ lies
between the increments of $J^s$ with $s$ fixed at either minimizer.
Continuity of $s^*$ gives the same linear term in both bounds,
hence \eqref{eq:grad} with continuous derivatives up to $z=0$.
There $q=s^*/(2\sigma^*)$, so \eqref{eq:stat} and
Lemma~\ref{le:road-properties} give $q=\kappa(p)$ if $s^*>0$
and $0=q\ge\kappa(p)\ge0$ otherwise.
\end{proof}

\begin{proof}[Proof of Theorem~\ref{th:path}]
Fix $0\le s<t/\beta$ and set $\sigma=t-\beta s$. For paths with $\Lambda(\sigma)=s$, the action \eqref{eq:action} is the reduced action in \cite[Eq.~(4.2)]{HuangPartI} with duration $\sigma$ and road coefficient $b$. Steps~1 and~2 of the proof of Theorem~4.2 there give the minimum $J^s(X,t)$ at fixed $s$. The equality conditions in Step~4 determine the path and the control uniquely up to changes in $\ell$ on a null set. Extending $\ell$ by zero on $(\sigma,t)$ gives an admissible pair for the present problem.

By Lemma~\ref{le:varphi}, $J^s(X,t)$ has a unique minimizer $s^*$. Taking $s=s^*$ in the construction at fixed $s$ gives the minimum $J(X,t)$ and the paths in parts~\ref{path:straight} and~\ref{path:road}.
\end{proof}

\subsection{The dual formula for the action}\label{sec:action-dual}

Let $\mathcal L$ denote the running cost in \eqref{eq:flux-action}. We first compute the convex conjugate of $J(X,1)$. For $P=(p,q)$, we claim that
\begin{equation}\label{eq:res}
 \overline H(P):=J(\cdot,1)^*(P)=\max\{H(p,q),\Hr(p)\}.
\end{equation}
By Theorem~\ref{th:path}, $J(X,1)$ is the least cost among paths from the origin to $X$. Taking the supremum over $X$ leaves the endpoint free. Since $X=\int_0^1\dot{\widehat\gamma}(r)\dd r$, we obtain
\begin{align*}
 \overline H(P)
 &=\sup_{X\in\bbR^2}\{P\cdot X-J(X,1)\}\\
 &=\sup_{\widehat\gamma(0)=0}\int_0^1
 \big[P\cdot\dot{\widehat\gamma}
 -\mathcal L(\widehat\gamma,\dot{\widehat\gamma})\big]\dd r .
\end{align*}
In the field the integrand is bounded above by $H(p,q)$. On the road $\dot{\widehat\gamma}_2=0$ almost everywhere, so the integrand reduces to $p\dot{\widehat\gamma}_1-L_{\rm r}(\dot{\widehat\gamma}_1)\le\Hr(p)$. A path spending time $\tau$ on the road therefore gives at most
\[
 (1-\tau)H(p,q)+\tau\Hr(p)\le\max\{H(p,q),\Hr(p)\}.
\]
To attain the upper bound, we distinguish two cases. If $\Hr(p)\ge H(p,q)$, the path $\widehat\gamma(r)=(r\Hr'(p),0)$ stays on the road and gives $p\Hr'(p)-L_{\rm r}(\Hr'(p))=\Hr(p)$ by Fenchel's equality. If $H(p,q)>\Hr(p)$, then $q\ne0$ since $\Hr(p)\ge H(p,0)$. Hence the path $\widehat\gamma(r)=2rP$ lies in the field for $r>0$ and gives $2|P|^2-L(2P)=H(p,q)$. This proves \eqref{eq:res}.

By Lemma~\ref{le:road-properties}\ref{road:admissibility}, the momenta
with $q\ge0$ for which the field Hamiltonian attains the maximum in
\eqref{eq:res} form the set
\begin{equation}\label{eq:admissible}
 K:=\{(p,q)\in\bbR^2:q\ge\kappa(p)\}.
\end{equation}

\begin{proposition}[Dual formula]\label{pr:modes}
For $X=(x,y)\in\bbR^2$ and $t>0$,
\begin{align}
 J(X,t)=t\overline H^*\left(\frac X t\right)=\max_{(p,q)\in K}\{px+q|y|-tH(p,q)\}.\label{eq:modes}
\end{align}
The unique maximizer in \eqref{eq:modes} is given by \eqref{eq:grad}.
\end{proposition}
\begin{proof}
Since $J(\cdot,1)$ is continuous and convex by Lemma~\ref{le:varphi}, it follows from \eqref{eq:res} that $J(\cdot,1)=J(\cdot,1)^{**}=\overline H^*$.
By homogeneity of degree one, we obtain
\[ J(X,t)=tJ(X/t,1)=t\overline H^*(X/t). \]

By definition,
\[ t\overline H^*\left(\frac X t\right)=\sup_{P\in\bbR^2}\{P\cdot X-t\overline H(P)\}. \]
Since $\overline H$ is continuous and superlinear, the supremum is attained at some $P=(p,q)$. By symmetry, we may assume $y\ge0$. Set $\widetilde q=\max\{|q|,\kappa(p)\}$ and $\widetilde P=(p,\widetilde q)\in K$. Then
\[
 \overline H(\widetilde P)=\overline H(P),\qquad \widetilde P\cdot X\ge P\cdot X.
\]
Thus $\widetilde P$ is also a maximizer. Since $\overline H=H$ on $K$, the second equality in \eqref{eq:modes} follows.

For uniqueness, let $(p,q)\in K$ be any maximizer and set $z=|y|$. By differentiability, $p=J_x$ and, if $z>0$, $q=J_z$. If $z=0$, maximizing over $q\ge\kappa(p)$ gives $q=\kappa(p)=J_z$ by Lemma~\ref{le:varphi}\ref{min:gradient}.
\end{proof}

\subsection{Proof of Theorem~\ref{th:explicit}}

We extend the dual formula for $J$ to convex initial costs $g$ on the
road. We then use this representation to verify the initial trace and
the viscosity inequalities for $v=\max\{J_g,0\}$. Uniqueness follows
by comparison.

\begin{proof}
\textbf{Step 1. Dual representation and regularity of $J_g$.}
Since $\sigma + bs \le t\max\{1,a/\alpha\}$ and $\sigma\le t$, we have
\begin{equation}\label{eq:coercive}
 \frac{x^2}{4t\max\{1,a/\alpha\}}+\frac{y^2}{4t}-t
 \le J(X,t)\le\frac{|X|^2}{4t}-t.
\end{equation}
The minimum in \eqref{eq:generalaction} is attained and the minimizers are locally bounded for $t>0$. In particular $J_g$ is continuous there.

Fix a minimizing starting point $(\xi,0)\in E$ in \eqref{eq:generalaction}. Set $s^*=s^*(x-\xi,y,t)$ and $\sigma^*=t-\beta s^*$. At the translated
endpoint $(x-\xi,y)$ and time $t$, \eqref{eq:grad} gives
\[
 p=J_x(x-\xi,|y|,t)=\frac{x-\xi}{2(\sigma^*+bs^*)},\quad
 q=J_z(x-\xi,|y|,t)=\frac{|y|+s^*}{2\sigma^*}.
\]
For $(\eta,0)\in E$ and $0<r<1$, set $\xi_r=(1-r)\xi+r\eta$. Since $E$ is convex, $(\xi_r,0)\in E$. By the minimality of $(\xi,0)$ and then the convexity of $g$,
\begin{align*}
 J(x-\xi,y,t)-J(x-\xi_r,y,t)
 \le g(\xi_r,0)-g(\xi,0)
 \le r\big(g(\eta,0)-g(\xi,0)\big).
\end{align*}
Dividing by $r$ and letting $r\to0+$ gives
\[
 g(\eta,0)\ge g(\xi,0)+p(\eta-\xi),\quad (\eta,0)\in E.
\]
Rearranging gives $p\eta-g(\eta,0)\le p\xi-g(\xi,0)$, with equality
at $\eta=\xi$. Thus, by the definition of the convex conjugate,
\[
 g^*(p)=\sup_{(\eta,0)\in E}\{p\eta-g(\eta,0)\}=p\xi-g(\xi,0).
\]
 
For any $(p',q')\in K$, the definition of $g^*$ and
Proposition~\ref{pr:modes} give
\begin{align*}
 p'x+q'|y|-tH(p',q')-g^*(p')
 &\le g(\xi,0)+p'(x-\xi)+q'|y|-tH(p',q')\\
 &\le g(\xi,0)+J(x-\xi,y,t)=J_g(X,t).
\end{align*}
At $(p',q')=(p,q)$, the first inequality is an equality since $g^*(p)=p\xi-g(\xi,0)$. The second is an equality precisely at $(p,q)$ by Proposition~\ref{pr:modes} applied at $(x-\xi,y,t)$. This proves \eqref{eq:generaldual} and the uniqueness of the maximizing pair.

When $y=0$, the only term depending on $q$ is $-tq^2$. Hence the maximum over $q\ge\kappa(p)$ is attained at $q=\kappa(p)$, yielding the one-dimensional Hopf formula.

The maximizing pair varies continuously for $t>0$. Indeed, from any sequence of nearby points we can extract a subsequence of minimizing starting points converging to a minimizer at the given point. Lemma~\ref{le:varphi} and uniqueness of the maximizing pair then give the assertion. Comparing the maxima in \eqref{eq:generaldual} at two nearby points as in the proof of Lemma~\ref{le:varphi}, we conclude that $J_g$ is $C^1$ on each closed branch for $t>0$, with $z=|y|$ and
\[
 (J_g)_x=p,\quad (J_g)_z=q,\quad (J_g)_t=-H(p,q).
\]

\smallskip\noindent\textbf{Step 2. The initial trace.}
The extension of $g(\cdot,0)$ by $+\infty$ is proper, lower semicontinuous and convex by Assumption~\ref{hyp:initial-cost}. Hence $g^{**}(x)=\widetilde g(x,0)$ by the Fenchel--Moreau theorem. For $X=(x,0)\in E$, the road formula and $\Hr\ge1$ give
\[
 J_g(x,0,t)\le\sup_{p\in\bbR}\{px-g^*(p)\}-t=g(X)-t.
\]
Since $g\ge0$ on $E$, taking the positive part gives \eqref{eq:subtrace} for every $t>0$.

For the lower trace, fix $(p,q)\in K$. For $Y=(x',y')$ and $\tau>0$,
the dual formula \eqref{eq:generaldual} gives
\[
 v(Y,\tau)\ge J_g(Y,\tau)
 \ge px'+q|y'|-\tau H(p,q)-g^*(p).
\]
Keeping $(p,q)$ fixed, we take the lower limit as $(Y,\tau)\to(X,0)$
with $\tau>0$ and then take the supremum over $(p,q)\in K$ to obtain
\[
 \liminf_{\substack{(Y,\tau)\to(X,0)\\\tau>0}}v(Y,\tau)
 \ge\sup_{(p,q)\in K}\{px+q|y|-g^*(p)\}=\widetilde g(X).
\]
Indeed, for $y=0$ every $p$ is admissible with $q=\kappa(p)$, so the supremum is $g^{**}(x)$. For $y\ne0$, take $p=0$ and let $q\to+\infty$, using $g^*(0)=-\inf_E g>-\infty$. This proves \eqref{eq:supertrace}.

\smallskip\noindent\textbf{Step 3. The viscosity inequalities.}
By Lemma~\ref{le:convert}, it suffices to verify the flux-limited tests on the road and the original inequalities in the field. 

Where $J_g>0$, the field equation follows from the derivatives in Step~1. At a point on the road where $J_g>0$, both outward derivatives of $v=J_g$ equal $\kappa(p)\ge0$. If $v-\phi$ has a local extremum there, then $\phi_x=p$ and $\phi_t=-\Hr(p)$. Write $p_1=\phi_y^+$ and $p_2=-\phi_y^-$. At a local maximum of $v-\phi$, we have $p_i\ge(J_g)_z=\kappa(p)$, so $H_i^-(p,p_i)=H(p,0)\le\Hr(p)$ for $i=1,2$. Hence $\phi_t+F_A(p,p_1,p_2)=0$. At a local minimum of $v-\phi$, we have $\phi_t+F_A(p,p_1,p_2)\ge\phi_t+\Hr(p)=0$ by \eqref{eq:flux}. Where $J_g<0$, the constant zero satisfies the obstacle problem.

At a point where $J_g=0$, the obstacle gives the subsolution inequality. To verify the supersolution inequality, suppose that $v-\phi$ attains a local minimum at such a point. As in Step~3 of the proof of Proposition~2.4 in \cite{HuangPartI}, we consider the variables $Z=(x,y,t)$ in the open fields and $Z=(x,t)$ on the road. There exists a $\theta\in[0,1]$ such that $D_Z\phi=\theta D_ZJ_g$.

In both cases we use convexity of $g^*$ and $g^*(0)=-\inf_E g\le0$ to obtain
\[
 g^*(\theta p)\le\theta g^*(p)+(1-\theta)g^*(0)\le\theta g^*(p).
\]
In the open fields, we first check that $(\theta p,\theta q)\in K$.
Since $(p,q)\in K$, we have $\theta q\ge0$ and, by Lemma~\ref{le:road-properties}\ref{road:admissibility},
\begin{align*}
 &\theta q+\beta H(\theta p,\theta q)-b\theta^2p^2\\
 &\quad=\theta^2\big(q+\beta H(p,q)-bp^2\big)
       +\theta(1-\theta)q+\beta(1-\theta^2)\ge0.
\end{align*}
Thus $(\theta p,\theta q)$ is admissible. Using the convexity estimate
above and the fact that $(p,q)$ maximizes \eqref{eq:generaldual}, we obtain
\begin{align*}
 0=J_g(X,t)&\ge\theta(px+q|y|)-tH(\theta p,\theta q)-g^*(\theta p)\\
 &\ge\theta\big(px+q|y|-g^*(p)\big)-tH(\theta p,\theta q)\\
 &=t\big(\theta H(p,q)-H(\theta p,\theta q)\big).
\end{align*}
Since $\phi_t=-\theta H(p,q)$, $\phi_x=\theta p$ and
$\phi_y=\theta\operatorname{sgn}(y)q$, the evenness of $H$ in its
second argument gives
\[
 \phi_t+H(\phi_x,\phi_y)=H(\theta p,\theta q)-\theta H(p,q)\ge0.
\]

On the road, note that $0=J_g=\max_k\{kx-t\Hr(k)-g^*(k)\}$, so that
\[
 t\Hr(k)\ge kx-g^*(k),\quad k\in\bbR,
\]
with equality at $k=p$. Taking $k=\theta p$ gives
\[
 t\Hr(\theta p)\ge\theta px-g^*(\theta p)
 \ge\theta\big(px-g^*(p)\big)=\theta t\Hr(p).
\]
Since $\phi_x=\theta p$ and $\phi_t=-\theta\Hr(p)$, we conclude that
\[
 \phi_t+F_A(\phi_x,p_1,p_2)
 \ge\Hr(\theta p)-\theta\Hr(p)\ge0.
\]

\smallskip\noindent\textbf{Step 4. Uniqueness.}
Let $v_1$ and $v_2$ be two continuous solutions satisfying
\eqref{eq:costtrace}. Corollary~\ref{co:shift} gives
$v_1(X,t+\tau)\le v_2(X,t)$ for all $t,\tau>0$.
Letting $\tau\to0+$ and interchanging the two solutions yields $v_1=v_2$.
\end{proof}

\section{Phase convergence and asymptotic spreading}\label{sec:convergence}

We return to \eqref{dbc} and use the dual formula to estimate
the rescaled phase $v^\e$ for both classes of initial data.

\subsection{Initial data and a priori estimates for the phase}\label{sec:initial-data}

We now specify the two classes of initial data introduced in Section~\ref{sec:intro}.
\begin{enumerate}[label=\textup{(\roman*)},leftmargin=*]
\item\label{data:compact} The support of $u_0$ is compact. We take $E=\{0\}$ and $g(0)=0$.
\item\label{data:tails} For some $\varpi>0$, $0<h<L$ and $C_0\ge1$,
\begin{equation}\label{eq:tails}
 C_0^{-1}e^{-\varpi|x|}\dso_{\{|y|\le h\}}
 \le u_0(x,y)\le C_0 e^{-\varpi|x|}\dso_{\{|y|\le L\}}.
\end{equation}
We take $E=\Gamma$ and $g(\xi,0)=\varpi|\xi|$.
\end{enumerate}

We use the comparison and regularity results of Proposition~\ref{pr:parabolic}.

Under \eqref{eq:scale} the support shrinks to the origin in case~\ref{data:compact} and to the road in case~\ref{data:tails}.
Let $I_A$ denote the function equal to zero on $A$ and $+\infty$ outside $A$.
In both cases,
\[
 g^*=I_{P_g},\quad P_g:=\operatorname{dom}g^*=
 \begin{cases}
 \bbR,&\text{in case~\ref{data:compact}},\\
 [-\varpi,\varpi],&\text{in case~\ref{data:tails}}.
 \end{cases}
\]
Thus \eqref{eq:generaldual} becomes
\begin{equation}\label{eq:commondual}
 J_g(X,t)=\max_{\substack{p\in P_g\\q\ge\kappa(p)}}
 \{px+q|y|-tH(p,q)\}.
\end{equation}

\begin{lemma}[A priori estimates for the phase]\label{le:vbdd}
There exist $C,K,N>0$ such that for every $\e>0$ and
$X\in\bbR^2$,
\begin{equation}\label{eq:exp-bound}
 v^\e(X,t)\ge \max\{J_g(X,t+\e),0\}-C\e,\quad t>0.
\end{equation}
For $t\ge2\e$ we have
\begin{equation}\label{eq:phase-upper}
 v^\e(X,t)\le
 \inf_{Y\in E}\left\{g(Y)+\frac{K|X-Y|^2}{t-\e}\right\}
 +N\e\log\frac{t-\e}{\e}+C\e.
\end{equation}
\end{lemma}
\begin{proof}
\textbf{Step 1. Lower bound.} Fix $p\in P_g$ and $q\ge\kappa(p)$. Consider
\[
 \underline v^\e(X,t)=px+q|y|-(t+\e)H(p,q)-C\e.
\]
Direct computation gives, for $y\ne0$,
\begin{align*}
 \underline v^\e_t-\e\Delta\underline v^\e+|\nabla\underline v^\e|^2+1-e^{-\underline v^\e/\e} =-e^{-\underline v^\e/\e}\le 0.
\end{align*}
On the road, 
\begin{align*}
 \alpha\underline v^\e_t-a\e\underline v^\e_{xx}+B[\underline v^\e]=-m\big(q+\beta H(p,q)-bp^2\big)\le0,
\end{align*}
by Lemma~\ref{le:road-properties}\ref{road:admissibility}. Thus $\underline v^\e$ is a subsolution of \eqref{dbc2}.

It remains to verify the initial inequality with a constant $C$ independent of $(p,q)$. Indeed, there exist $M\ge1$ and $R>0$ such that
\[
 u_0(X)\le M\exp\{-px-q|y|+R(|p|+q)\}.
\]
For compact support take $R$ large enough to contain the support in $B_R(0)$ and $M\ge\norm{u_0}_\infty$. Under \eqref{eq:tails} take $R=L$ and $M=C_0$, using $|p|\le \varpi$.

Choosing $C\ge\log M+R^2/2$ and applying the bound on $u_0$ at
$X/\e$, we obtain
\begin{align*}
 v^\e(X,0)&=-\e\log u_0(X/\e)\\
 &\ge px+q|y|-\e R(|p|+q)-\e\log M\\
 &\ge px+q|y|-\e H(p,q)-\e\left(\frac{R^2}{2}+\log M\right)\\
 &\ge px+q|y|-\e H(p,q)-C\e =\underline v^\e(X,0),
\end{align*}
where $-\log 0=+\infty$. 

Weak comparison of $u^\e$ with the supersolution
$e^{-\underline v^\e/\e}$ gives $v^\e\ge\underline v^\e$.
Maximizing over $(p,q)$ in \eqref{eq:commondual} yields $v^\e(X,t)\ge J_g(X,t+\e)-C\e$. Also $u\le M$ by comparison with the constant $M$, so $v^\e\ge-\e\log M$. This proves \eqref{eq:exp-bound}.

\smallskip\noindent\textbf{Step 2. Upper bound near the starting point.}
Fix $Y=(\xi,0)\in E$. In both cases $Y/\e\in E$ and $\e g(Y/\e)=g(Y)$. Applying \eqref{eq:lower} of Lemma~\ref{le:density-bounds} at $(X/\e,t/\e)$ with starting point $Y/\e$ gives
\begin{equation}\label{eq:phase-inner}
 v^\e(X,t)\le g(Y)-\e\log c_0,\quad |X-Y|\le\e,\quad \e\le t\le2\e,
\end{equation}
where $c_0\in(0,1)$ is independent of $Y$ and $\e$.

\smallskip\noindent\textbf{Step 3. Extension of the upper bound.}
For $X\in\bbR^2$ and $t>0$ set
\[
 z^\e(X,t)=g(Y)+\frac{K|X-Y|^2}{t}
 +N\e\log\frac{t}{\e}+C\e,
\]
where
\[
 K\ge\frac14\max\{1,\alpha/a\},\quad
 N\ge\max\{4K,2aK/\alpha\}.
\]
In the field we have
\begin{align*}
 z^\e_t-\e\Delta z^\e+|\nabla z^\e|^2+1
 &=1+(N-4K)\frac{\e}{t}
   +K(4K-1)\frac{|X-Y|^2}{t^2}\ge1.
\end{align*}
For $|X-Y|\ge\e$, writing $r=t/\e$ gives
\[
 z^\e(X,t)\ge g(Y)+\e\big(K/r+N\log r+C\big).
\]
Since $K/r+N\log r$ is bounded below for $r>0$, we may choose $C\ge-\log c_0$ so that $z^\e\ge g(Y)-\e\log c_0$ in this exterior region. The same bound holds on the whole plane for $t\ge\e$, since then $\log(t/\e)\ge0$. In both regions $e^{-z^\e/\e}\le1$, which gives the field inequality.

On the road both normal derivatives vanish, so
\begin{align*}
 \alpha z^\e_t-a\e z^\e_{xx}+B[z^\e]
 &=(\alpha N-2aK)\frac{\e}{t}
 +K(4aK-\alpha)\frac{(x-\xi)^2}{t^2}\ge0.
\end{align*}
Thus $z^\e$ is a supersolution of \eqref{dbc2} for $|X-Y|\ge\e$ or $t\ge\e$.

As in \cite{HuangPartI}, we compare the densities. Set $w^\e=e^{-z^\e/\e}$, a subsolution of the rescaled parabolic problem in these regions. For $|X-Y|\ge\e$, $w^\e$ extends continuously to zero at $t=0$ and tends to zero as $|X|\to\infty$ uniformly on bounded time intervals. On $|X-Y|=\e$, \eqref{eq:phase-inner} gives
\[
 w^\e(X,t)\le c_0e^{-g(Y)/\e}\le u^\e(X,t+\e),\quad 0<t\le\e.
\]
Comparison gives $w^\e(X,t)\le u^\e(X,t+\e)$ throughout the exterior region for $0<t\le\e$. At $t=\e$ the same inequality holds for $|X-Y|\le\e$ by \eqref{eq:phase-inner}. We can therefore compare on the whole plane from time $\e$ onward, obtaining
\[
 v^\e(X,t+\e)\le z^\e(X,t),\quad X\in\bbR^2,\quad t\ge\e.
\]
Replacing $t$ by $t-\e$ and taking the infimum over $Y\in E$ proves \eqref{eq:phase-upper}.
\end{proof}

\subsection{Convergence of the phase}

By Lemma~\ref{le:vbdd}, the phases $v^\e$ are uniformly bounded
on each compact subset of $\bbR^2\times\bbR_+$ for all sufficiently
small $\e$. Thus the upper and lower half-relaxed limits
\[
 v^*(X,t)=\limsup_{\substack{\e\to0\\(Y,\tau)\to(X,t)}}v^\e(Y,\tau),
 \quad
 v_*(X,t)=\liminf_{\substack{\e\to0\\(Y,\tau)\to(X,t)}}v^\e(Y,\tau)
\]
are well defined and finite for $t>0$. By the continuity of $J_g$
and \eqref{eq:exp-bound}--\eqref{eq:phase-upper}, we have
\begin{equation}\label{eq:taillower}
 (J_g(X,t))_+\le v_*(X,t)\le v^*(X,t)
 \le\inf_{Y\in E}\left\{g(Y)+K\frac{|X-Y|^2}{t}\right\}.
\end{equation}
For the last inequality we first fix $Y$ and take the upper limit, then minimize over $E$. In particular, taking $Y=X$ gives 
\begin{equation}\label{eq:phase-upper-trace}
 v^*(X,t)\le g(X),\quad X\in E,\quad t>0.
\end{equation}

\begin{theorem}[Convergence of the phase]\label{th:phase}
For either class of data in Section~\ref{sec:initial-data}, $v^\e$ converges locally uniformly on $\bbR^2\times\bbR_+$ to the unique continuous viscosity solution of \eqref{dbc3} with initial cost $g$, given by \eqref{eq:generalphase}.
\end{theorem}
\begin{proof}
As in the proof of Lemma~3.3 in \cite{HuangPartI}, to show that $v^*$ is a viscosity subsolution of \eqref{dbc3}, it suffices to consider test functions $\phi$ that are $C^2$ in space and $C^1$ in time on each closed branch. The field argument is unchanged. At an approximating maximum of $v^\e-\phi$ on the road, $v^\e_t=\phi_t$, so the road equation in \eqref{dbc2} gives
\[
 \alpha\phi_t+B[\phi]\le a\e v^\e_{xx}\le a\e\phi_{xx}.
\]
By \eqref{eq:phase-upper-trace}, Corollary~\ref{co:shift} applies to
$v^*$ and the solution $v$ of Theorem~\ref{th:explicit}. Applying it
at time $t-\tau$ and using \eqref{eq:taillower}, we obtain
\[
 v(X,t)\le v_*(X,t)\le v^*(X,t)\le v(X,t-\tau),
 \quad 0<\tau<t.
\]
Letting $\tau\to0$ gives $v^*=v_*=v$ by continuity, hence
locally uniform convergence for $t>0$.
\end{proof}

\subsection{Asymptotic spreading}\label{sec:boxes}

\begin{lemma}\label{le:density}
Let $u^\e(X,t)=u(X/\e,t/\e)$ and let $v$ be the limiting phase in
Theorem~\ref{th:phase}. As $\e\to0$,
\[
\begin{cases}
 u^\e\to0 &\text{locally uniformly in }\{v>0\},\\
 u^\e\to1 &\text{locally uniformly in }\operatorname{int}\{v=0\}.
\end{cases}
\]
\end{lemma}

\begin{proof}
\smallskip\noindent\textbf{Step 1. Decay outside the front.}
On compact subsets of $\{v>0\}$, Theorem~\ref{th:phase} gives a
uniform positive lower bound for $v^\e$ for small $\e$.
Thus \eqref{eq:scale} gives $u^\e\to0$ uniformly on each such set.

\smallskip\noindent\textbf{Step 2. Convergence to one inside the front.}
The upper bound follows from \eqref{eq:bounds}.
For the lower bound we modify the test function in
\cite{HuangPartI} following Henderson and Lam
\cite[Eqs.~(4.47)--(4.50)]{Henderson2026}.
Fix a compact set $\mathcal K\subset\operatorname{int}\{v=0\}$ and choose
$r>0$ so that its closed $r$-neighborhood $\mathcal K_r$ lies in
the same open set. For $0<\delta<1/2$ set
\[
 \Phi_\delta(s)=1+\frac{\delta s}{1+s},\quad s\ge0.
\]
For each $(X_0,t_0)\in\mathcal K$ let
$(X_\e,t_\e)$ maximize $v^\e-\rho^\e$ on
$\overline{B_r(X_0,t_0)}$, where
\[
 \rho^\e(X,t)=|X-X_0|^2+(t-t_0)^2
 -\e\log\Phi_\delta(|y|/\e).
\]
Since $v^\e\to0$ uniformly on $\mathcal K_r$ by
Theorem~\ref{th:phase} and $1\le\Phi_\delta\le1+\delta$, we have
\[
 |X_\e-X_0|^2+(t_\e-t_0)^2\le2\sup_{\mathcal K_r}|v^\e|+\e\log(1+\delta)\to0
\]
uniformly on $\mathcal K$. Thus the maximum is attained in the
interior of the ball for small $\e$.

We claim that $y_\e\ne0$. Otherwise, since
$\Phi_\delta'(0)/\Phi_\delta(0)=\delta$, the one-sided derivative
inequalities at the maximum give
\[
 \mu(v^\e_y)^+-\nu(v^\e_y)^-
 \le -2(\mu-\nu)y_0-m\delta=-m\delta+o(1).
\]
On the other hand, the road equation in \eqref{dbc2} gives
\[
 \mu(v^\e_y)^+-\nu(v^\e_y)^-
 =\alpha v^\e_t-a\e v^\e_{xx}+a(v^\e_x)^2
 \ge 2\alpha(t_\e-t_0)-2a\e,
\]
a contradiction for fixed $\delta$ and small $\e$.

We may thus use the field equation in \eqref{dbc2} at $(X_\e,t_\e)$.
Writing $s=|y_\e|/\e$ and $h=\log\Phi_\delta$, we have
\begin{align*}
 u^\e(X_\e,t_\e)-1
 &\ge \rho^\e_t-\e\Delta\rho^\e+|\nabla\rho^\e|^2\\
 &\ge h''(s)+h'(s)^2+o(1)\\
 &=\frac{\Phi_\delta''(s)}{\Phi_\delta(s)}+o(1)
 \ge -2\delta+o(1).
\end{align*}
Here we used $\rho^\e_y=2(y_\e-y_0)-\operatorname{sgn}(y_\e)h'(s)$
and $0\le h'\le\delta$, so the error is uniform on $\mathcal K$.
By maximality,
$v^\e(X_\e,t_\e)-v^\e(X_0,t_0)\ge-\e\log(1+\delta)$, so
\[
 u^\e(X_0,t_0)\ge\frac{u^\e(X_\e,t_\e)}{1+\delta}
 \ge\frac{1-2\delta+o(1)}{1+\delta}
\]
uniformly on $\mathcal K$. Letting first $\e\to0$ and then
$\delta\to0$ completes the proof.
\end{proof}

For both classes of initial data we define
\[
 \Omega_g=\{X\in\bbR^2:J_g(X,1)<0\}.
\]

\begin{theorem}[Asymptotic spreading]\label{th:spread}
Under the assumptions of Theorem~\ref{th:phase}, for every $0<\delta<1$
we have
\begin{subequations}\label{eq:spread}
\begin{align}
 \lim_{t\to\infty}\sup_{X\notin(1+\delta)t\Omega_g}u(X,t)&=0,\label{eq:spread-out}\\
 \lim_{t\to\infty}\sup_{X\in(1-\delta)t\Omega_g}|u(X,t)-1|&=0.\label{eq:spread-in}
\end{align}
\end{subequations}
\end{theorem}
\begin{proof}
Since $H\ge1$, the dual formula \eqref{eq:commondual} gives
\[
 J_g((1-\delta)X,1)\le(1-\delta)J_g(X,1)-\delta
 \le-\delta,\quad X\in\Omega_g.
\]
All sublevel sets of $J_g(\cdot,1)$ are compact. Indeed, if
$J_g(X,1)\le c$, then any minimizer $Y$ in \eqref{eq:generalaction}
satisfies $g(Y)\le c+1$ and $J(X-Y,1)\le c$. Thus both $Y$ and
$X-Y$ are bounded by the compactness of the sublevel sets of $g$
and \eqref{eq:coercive}. The claim follows by continuity.
By \eqref{eq:generalphase}, $\{X:J_g(X,1)\le-\delta\}\times\{1\}$ is a compact
subset of $\operatorname{int}\{v=0\}$. Applying Lemma~\ref{le:density}
with $\e=1/t$ gives \eqref{eq:spread-in}.

For $X\notin(1+\delta)\Omega_g$, choose a maximizing pair $(p,q)$
in \eqref{eq:commondual} at $(X/(1+\delta),1)$. Since the maximum
is nonnegative, $px+q|y|\ge(1+\delta)H(p,q)$. Testing the same
pair at $(X,1+\e)$ gives
\[
 J_g(X,1+\e)\ge(\delta-\e)H(p,q)\ge\delta-\e,\quad 0<\e<\delta.
\]
Thus \eqref{eq:exp-bound} gives $v^\e(X,1)\ge\delta-(1+C)\e$
uniformly on the entire exterior. By \eqref{eq:scale} this proves
\eqref{eq:spread-out} with $\e=1/t$.
\end{proof}

\section{Expansion shapes and spreading speeds}\label{sec:shapes}

We first describe the geometry of $\Omega_g$ for both classes of
initial data. By \eqref{eq:commondual}, $J_g(\cdot,1)$ is convex
and even in each coordinate, since $q\ge0$, $P_g$ is symmetric
and $\kappa$ is even. Thus $\Omega_g$ is convex and symmetric
about both axes. It is bounded since $J_g(\cdot,1)$ has compact
sublevel sets, as shown in the proof of Theorem~\ref{th:spread}.
Taking the starting point $0$ in \eqref{eq:generalaction} gives
\[
 J_g(X,1)\le J(X,1)\le |X|^2/4-1,
\]
so $B_2(0)\subset\Omega_g$.

Along each ray $J_g(\cdot,1)$ is convex, equals $-1$ at the origin
and has a unique zero. Hence
$\overline{\Omega_g}=\{X:J_g(X,1)\le0\}$.

Differentiating the expressions minimized in \eqref{phi} and
\eqref{eq:tail-reduced} below at fixed $s$ shows that
$J_g(\cdot,1)$ increases strictly in each coordinate in the
first quadrant. Since $J_g(0,y,1)=y^2/4-1$, the front in this
quadrant is a strictly decreasing graph $x=F(y)$.
Its height increases strictly from $0$ to $2$ as the polar
angle increases from $0$ to $\pi/2$.

Since \eqref{eq:commondual} gives $J_g(X,t)=tJ_g(X/t,1)$,
Theorem~\ref{th:phase} yields
\[
 \{X:v(X,t)=0\}=t\overline{\Omega_g},\quad t>0.
\]
By the spreading estimates \eqref{eq:spread}, the speed in direction
$\mathbf{e}_\theta=(\cos\theta,\sin\theta)$ is therefore the unique positive
root of $J_g(r\mathbf{e}_\theta,1)=0$ in $r$.

We first describe the front for compactly supported data and the
optimal paths for exponential tails. In Section~\ref{sec:directional}
we derive the directional speed formulas used in Section~\ref{sec:rates}
to classify the fronts. The proofs of the results in
Sections~\ref{sec:compact}, \ref{sec:tails} and~\ref{sec:rates}
are elementary but lengthy, so we collect them in Section~\ref{sec:front-proofs}.

\subsection{Compactly supported initial data}\label{sec:compact}

For compactly supported data, $E=\{0\}$ and $g(0)=0$, so $J_g=J$. The corresponding initial trace is described in Remark~\ref{rem:initial-trace}. We write $\Omega_0=\{X:J(X,1)<0\}$ and refer to $\partial\Omega_0$ as the compact front.

\begin{theorem}[The expansion shape for compactly supported data]\label{th:main}
The set $\Omega_0$ is strictly convex and admits the representation
\[
 \Omega_0=\{r \mathbf{e}_\theta:0\le\theta<2\pi,\ 0\le r<R_0(\theta)\}.
\]
The function $R_0$ is even and $\pi$-periodic. In the first quadrant
the following alternatives hold.

\begin{enumerate}[label=\textup{(\roman*)},leftmargin=*,nosep]
\item\label{spread:disk} If $a\le2\alpha$, then $R_0(\theta)=2$
for $0\le\theta\le\pi/2$.

\item\label{spread:enhanced} If $a>2\alpha$, then $R_0$ decreases
strictly from $R_0(0)>2$ to $2$ on $[0,\theta_0]$ and equals $2$
on $[\theta_0,\pi/2]$, where
\begin{equation}\label{theta0}
 \sin\theta_0=
 \frac{2(b-2\beta)}{1+\sqrt{1+4b(b-2\beta)}} .
\end{equation}
At each critical direction the enhanced arc of $\partial\Omega_0$
meets the circle of radius two tangentially. At each tip $(\pm R_0(0),0)$
the boundary has a corner with interior angle $\omega=2\arctan(p_*/q_*)$,
where $(p_*,q_*)$ is the unique positive solution of
\[
 H(p_*,q_*)=\Hr(p_*)=R_0(0)p_*.
\]
In particular, $q_*=\kappa(p_*)>0$ and $p_*>p_c$.
\end{enumerate}
\end{theorem}

\begin{figure}[H]
\centering
\begin{tikzpicture}[x=33pt,y=33pt,>=stealth,font=\footnotesize,
  front/.style={line width=1pt,line join=round},
  switch/.style={line width=.6pt,dash pattern=on 3.5pt off 2pt},
  guide/.style={line width=.53pt,densely dotted},
  axis/.style={->,line width=.3pt}]
 \foreach \h in {0,5.12}{
  \begin{scope}[shift={(\h,0)}]
   \draw[axis] (0,0)--(4.05,0) node[above left,inner sep=1.5pt] {$x$};
   \draw[axis] (0,-2.36)--(0,2.52) node[right,inner sep=1.5pt] {$y$};
   \node[below left,inner sep=1.5pt] at (0,0) {$0$};
   \foreach \j in {-1,1}{
    \draw[thin] (-.055,2*\j)--(.055,2*\j);
    \node[left,inner sep=3pt] at (0,2*\j) {$\ifnum\j<0 -\fi 2$};
   }
   \node at (.49,1.10) {$\Omega_0$};
   \node at (.54,-1.19) {$s^*=0$};
  \end{scope}
 }
 \draw[front] (0,-2) arc (-90:90:2);
 \pgfmathsetmacro{\yend}{sqrt(23/3)-1}
 \draw[switch,domain=-\yend:\yend,samples=101,variable=\v]
  plot ({sqrt(1.5*(3+(1+abs(\v))^2))},\v);
 \node at (3.40,.32) {$s^*>0$};
 \node[below right,inner sep=2pt] at (2,0) {$2$};
 \node at (1.89,-2.72) {\textup{(a)} $\alpha<a<2\alpha$};
 \begin{scope}[shift={(5.12,0)}]
  \pgfmathsetmacro{\xtip}{5/sqrt(3)}
  \def\halfangle{60}
  \pgfmathsetmacro{\qcrit}{(sqrt(193)-1)/16}
  \pgfmathsetmacro{\critangle}{asin(\qcrit)}
  \draw[guide] (-\critangle:2) arc (-\critangle:\critangle:2);
  \draw[switch,domain=-2.35:2.35,samples=101,variable=\v]
   plot ({sqrt((3+(1+abs(\v))^2)/7)},\v);
  \foreach \j in {-1,1}{
   \begin{scope}[yscale=\j]
    \draw[front] (\critangle:2) arc (\critangle:90:2);
    \draw[front,domain=0.25:\qcrit,samples=80,variable=\q]
     plot ({16*sqrt((1+\q+\q*\q)/7)*(1-\q*\q)/(2+\q)},
           {(4*\q-1)*(4*\q*\q+7*\q+6)/(7*(2+\q))});
    \fill (\critangle:2) circle[radius=1.2pt];
   \end{scope}
  }
  \draw[thin] (0,0)--(\critangle:2);
  \draw[thin] (.36,0) arc (0:\critangle:.36);
  \node at (.53,.25) {$\theta_0$};
  \node at (1.89,1.87) {$2\mathbf{e}_{\theta_0}$};
  \begin{scope}[shift={(\xtip,0)}]
   \foreach \j in {-1,1}
    \draw[thin] (0,0)--({180+\j*\halfangle}:1.38);
   \draw[semithick] ({180-\halfangle}:.68) arc ({180-\halfangle}:{180+\halfangle}:.68);
   \node[fill=white,inner sep=.65pt] at (-.41,0) {$\omega$};
   \fill (0,0) circle[radius=1.25pt];
   \node[below right,inner sep=2.5pt] {$R_0(0)$};
  \end{scope}
  \node at (1.46,-.50) {$s^*>0$};
  \node at (1.89,-2.72) {\textup{(b)} $a>2\alpha$};
 \end{scope}
\end{tikzpicture}
\caption{Right halves of the expansion fronts for $\alpha=2$ and $\mu=\nu=1$,
with $a=10/3$ in (a) and $a=16$ in (b). The solid curves show $\partial\Omega_0$.
The dashed hyperbolic arcs $(a/2-1)x^2-(1+|y|)^2=3$ separate
$s^*(X,1)=0$ from $s^*(X,1)>0$. They lie outside the front in (a)
and cross it at the critical directions in (b). The dotted arc lies on the
circle of radius two. The interior angle at the right tip in (b) is $\omega=2\pi/3$.}
\label{fig:shape}
\end{figure}
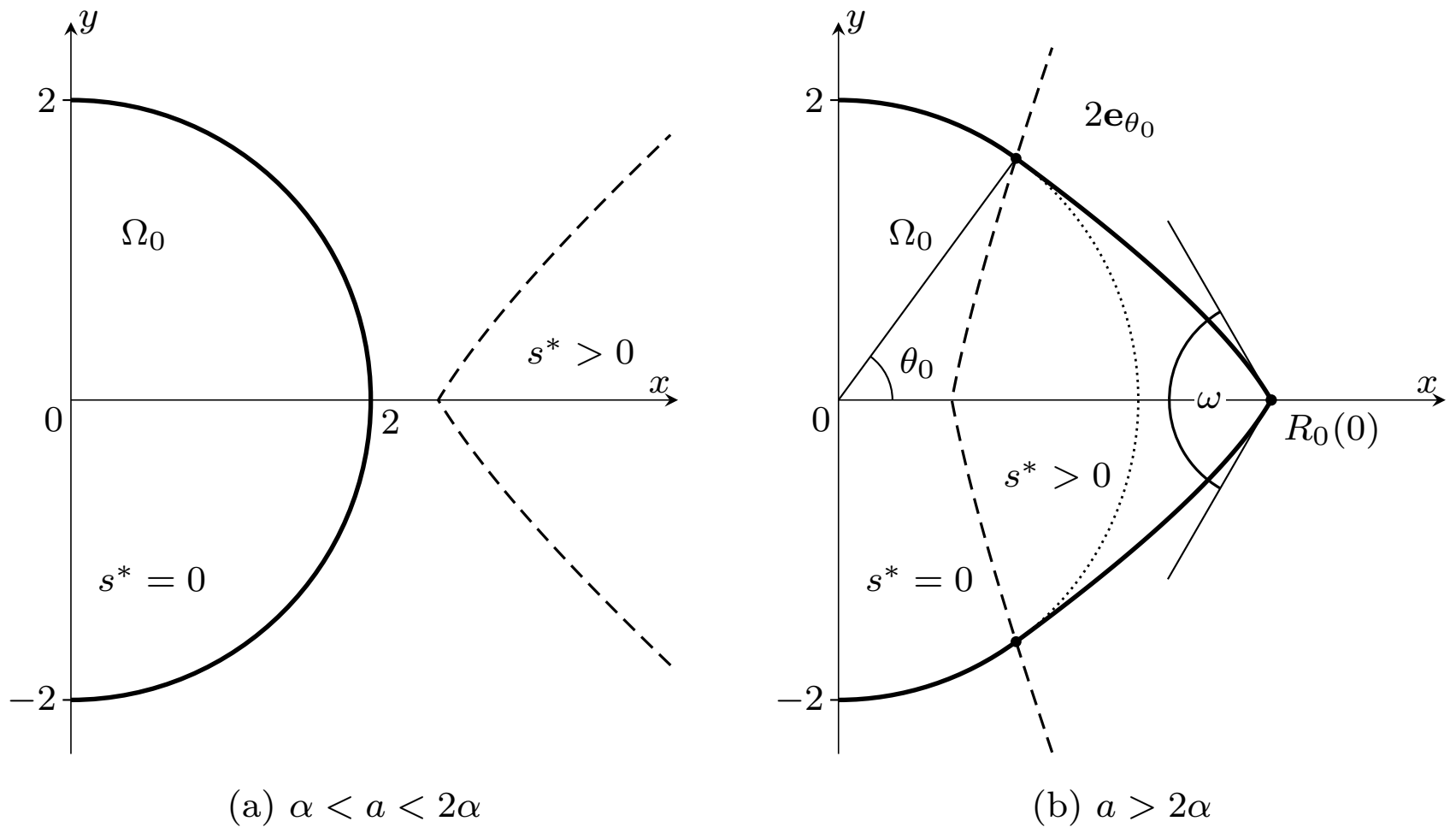

Figure~\ref{fig:shape} compares the two regimes on either side of $a=2\alpha$.

We record two identities used in the analysis of both classes of data. At a point $X=(x,y)\in\partial\Omega_0$ with $y\ge0$, let $s^*=s^*(X,1)$, $\sigma^*=1-\beta s^*$ and $(p,q)=(J_x,J_z)$ as in \eqref{eq:grad}. Substitution into \eqref{phi} and use of \eqref{eq:stat} give
\[
 0=J(X,1)=\sigma^*(p^2+q^2-1)+bp^2s^*
          =p^2+q^2-1+(q+2\beta)s^*.
\]
Consequently,
\begin{equation}\label{eq:zero}
 \sigma^*(1-p^2-q^2)=bp^2s^*,\qquad
 s^*=\frac{1-p^2-q^2}{q+2\beta}.
\end{equation}
For $a>2\alpha$, we identify the pair $(p_*,q_*)$ in Theorem~\ref{th:main} with the momenta at the right tip,
\begin{equation}\label{eq:corner}
 p_*=J_x(R_0(0),0,1),\qquad
 q_*=J_z(R_0(0),0,1)=\kappa(p_*)=\frac{s^*}{2\sigma^*}.
\end{equation}
Indeed, $R_0(0)>2$ forces $s^*>0$ there, since $s=0$ gives a strictly positive action. Thus \eqref{eq:grad} gives $p>0$ and $q=\kappa(p)>0$, and \eqref{eq:modes} yields $\Hr(p)=R_0(0)p$.

\begin{remark}\label{rem:far-field}
For $\alpha<a\le2\alpha$, the spreading speed remains equal to the classical Fisher--KPP speed $2$ in every direction. Far ahead of the front along the road, however, the density decays more slowly than under ordinary diffusion. We discuss this effect in Section~\ref{sec:diffusivity}.
\end{remark}

\subsection{Exponentially decaying initial data}\label{sec:tails}

For the data in \eqref{eq:tails}, we write $J_{\varpi}$ and
$\Omega_{\varpi}$ for the action and the expansion shape associated
with $g(\xi,0)=\varpi|\xi|$ on $E=\Gamma$. By \eqref{eq:generalaction},
\begin{equation}\label{eq:tailcost}
 J_{\varpi}(X,t)=\min_{\xi\in\bbR}
 \{\varpi|\xi|+J(x-\xi,y,t)\}.
\end{equation}

We now extend Theorem~\ref{th:path} to paths with a free starting point on the road. Let $\mathcal U_\xi(X,t)$ be defined as $\mathcal U(X,t)$ with $\gamma(0)=(\xi,0)$ in place of $\gamma(0)=0$. For these data, $s^*$ and $\sigma^*$ also depend on $\varpi$. We suppress this dependence when the initial cost is clear.

\begin{proposition}[Value and minimizing path for exponential tails]\label{pr:tail-path}
Let $X=(x,y)\in\bbR^2$ and $t>0$. Then
\begin{align}
 J_{\varpi}(X,t)
 &=\min_{\substack{\xi\in\bbR\\(\gamma,\ell)\in\mathcal U_\xi(X,t)}}
 \{\varpi|\xi|+\mathcal A(\gamma,\ell)\}\notag\\
 &=\min_{0\le s<t/\beta}
 \left\{\frac{x^2-\xi_s^2}{4D_s}
       +\frac{(|y|+s)^2}{4\sigma}-\sigma\right\},
 \label{eq:tail-reduced}
\end{align}
where
\[
\sigma=t-\beta s,\quad D_s=\sigma+bs,\quad \xi_s=\operatorname{sgn}(x)(|x|-2\varpi D_s)_+.
\]
Let $s^*$ be the unique minimizer in \eqref{eq:tail-reduced} and set $\xi^*=\xi_{s^*}$ and $\sigma^*=t-\beta s^*$. The unique optimal starting point is $(\xi^*,0)$. Translate the minimizing path of Theorem~\ref{th:path} for the endpoint $(x-\xi^*,y)$ by $(\xi^*,0)$ and retain its control. This gives the unique minimizing pair up to equality of the control almost everywhere. In particular, if $s^*>0$, \eqref{eq:path} gives $\gamma_1(\tau)=\xi^*+(x-\xi^*)(\tau+b\Lambda(\tau))/D_{s^*}$.
\end{proposition}

To characterize the optimal local time in Proposition~\ref{pr:tail-path}, set
\[
 \Phi(s)=\frac{x^2-\xi_s^2}{4D_s}+\frac{(|y|+s)^2}{4\sigma}-\sigma,\quad 0\le s<t/\beta.
\]
\begin{lemma}[Optimal local time for exponential tails]\label{le:tail-time}
For each $X=(x,y)\in\bbR^2$ and $t>0$, $\Phi$ is strictly convex on $[0,t/\beta)$ and has a unique minimizer $s^*=s^*(X,t)$.  The function $s^*$ is continuous and homogeneous of degree one
in $(X,t)$.
\begin{enumerate}[label=\textup{(\roman*)},leftmargin=*,nosep]
\item\label{tail-time:positive} We have $s^*>0$ if and only if
\[
 (b-\beta)\min\{x^2,4t^2\varpi^2\}>2t|y|+\beta y^2+4\beta t^2.
\]
In particular, $s^*\equiv0$ if $\varpi\le p_c$.
\item\label{tail-time:dual} Set
\[
 p=\frac{x-\xi^*}{2D_{s^*}},\quad q=\frac{|y|+s^*}{2\sigma^*}.
\]
Then
\[
 q=\max\left\{\kappa(p),\frac{|y|}{2t}\right\},\quad
 s^*=\frac{(2t\kappa(p)-|y|)_+}{1+2\beta\kappa(p)}.
\]
\end{enumerate}
\end{lemma}

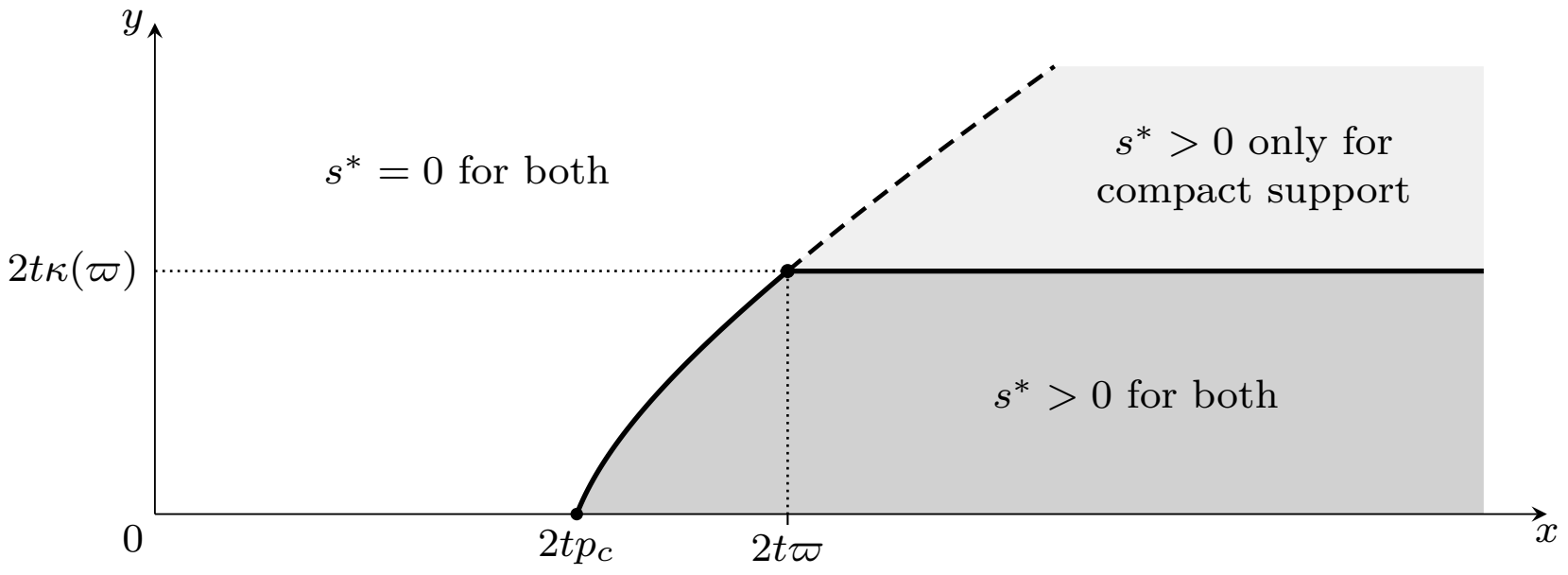
\begin{figure}[!htbp]
\centering
\begin{tikzpicture}[x=42pt,y=27pt,>=stealth,font=\footnotesize,
  axis/.style={->,line width=.35pt},
  boundary/.style={line width=1pt,line join=round},
  guide/.style={densely dotted,line width=.5pt}]
 \pgfmathsetmacro{\yc}{(sqrt(21)-1)/2}
 \fill[black!18] plot[domain=0:\yc,samples=50,variable=\v]
   ({sqrt(4+\v+\v*\v)},\v) -- (6.3,\yc) -- (6.3,0) -- cycle;
 \fill[black!6] plot[domain=\yc:3.3,samples=40,variable=\v]
   ({sqrt(4+\v+\v*\v)},\v) -- (6.3,3.3) -- (6.3,\yc) -- cycle;
 \draw[axis] (0,0)--(6.6,0) node[below,inner sep=2pt] {$x$};
 \draw[axis] (0,0)--(0,3.62) node[left,inner sep=2pt] {$y$};
 \node[below left,inner sep=2pt] at (0,0) {$0$};
 \draw[guide] (0,\yc) node[left,inner sep=3pt] {$2t\kappa(\varpi)$}
   -- (3,\yc) -- (3,0);
 \draw[boundary] plot[domain=0:\yc,samples=50,variable=\v]
   ({sqrt(4+\v+\v*\v)},\v) -- (6.3,\yc);
 \draw[line width=.85pt,dash pattern=on 3.5pt off 2pt]
   plot[domain=\yc:3.3,samples=40,variable=\v] ({sqrt(4+\v+\v*\v)},\v);
 \fill (3,\yc) circle[radius=1.4pt];
 \fill (2,0) circle[radius=1.25pt] node[below,inner sep=3pt] {$2tp_c$};
 \draw (3,0)--++(0,-.08) node[below,inner sep=1.7pt] {$2t\varpi$};
 \node at (1.48,2.54) {$s^*=0$ for both};
 \node at (4.65,.88) {$s^*>0$ for both};
 \node[align=center] at (5.21,2.55) {$s^*>0$ only for\\compact support};
\end{tikzpicture}
\caption{Optimal local time for $\varpi>p_c$ (Remark~\ref{rem:tail-switch}). Beyond $x=2t\varpi$,
the dashed arc gives the boundary of $\{s^*>0\}$ for compactly
supported data and the horizontal ray gives it for exponential tails.}
\label{fig:tail-switch}
\end{figure}

\begin{remark}\label{rem:tail-switch}
Suppose $\varpi>p_c$. In the first quadrant, the curve separating $s^*=0$ from $s^*>0$ coincides with that for compactly supported data up to $x=2t\varpi$. Beyond this point, the curve for exponential tails continues horizontally, while the one for compactly supported data keeps rising. See Figure~\ref{fig:tail-switch}.
\end{remark}

\subsection{Effective Hamiltonian and directional speeds}\label{sec:directional}

By symmetry about both axes, we work in the closed first quadrant
$x,y\ge0$ and take $\theta\in[0,\pi/2]$. For $P=(p,q)$, recall
$\overline H(P)=\max\{H(p,q),\Hr(p)\}$ from \eqref{eq:res} and set
\[
 \overline H_g(P)=\overline H(P)+I_{P_g}(p).
\]
The initial data thus restrict the range of tangential momenta.

Since $\overline H_g$ is even in each variable, we may restrict
the optimization to $P\ge0$, meaning $p,q\ge0$. For either class
of data, \eqref{eq:commondual} gives
\begin{equation}\label{eq:effective-action}
 J_g(X,t)=\max_{P\ge0}\{P\cdot X-t\overline H_g(P)\}
 =t\overline H_g^*(X/t).
\end{equation}
Indeed, replacing $q$ by $\max\{q,\kappa(p)\}$ preserves
$\overline H_g(P)$ and can only increase $P\cdot X$.
For $q\ge\kappa(p)$ we have $\overline H(P)=H(P)$.

Let $R_g(\theta)$ denote the spreading speed in direction $\mathbf{e}_\theta$.
We have $R_g=R_0$ for compactly supported data and $R_g=R_{\varpi}$
for the data in \eqref{eq:tails}. Recall from \eqref{eq:admissible}
and Section~\ref{sec:initial-data} that $g^*=I_{P_g}$ and
\[
 P\in K\iff q\ge\kappa(p),\quad
 P_g\cap[0,+\infty)=\begin{cases}
 [0,+\infty),&\text{for compact support},\\
 [0,\varpi],&\text{under \eqref{eq:tails}}.
 \end{cases}
\]

\begin{theorem}[Variational formula for directional speeds]\label{th:speed}
For either class of initial data and $\theta\in[0,\pi/2]$,
\begin{equation}\label{eq:directional-speed}
 R_g(\theta)=\min_{\substack{P\ge0\\P\cdot\mathbf e_\theta>0}}
 \frac{\overline H_g(P)}{P\cdot\mathbf e_\theta}
 =\min_{\substack{P\in K,\ p\in P_g\\p\ge0,\ P\cdot\mathbf e_\theta>0}}
 \frac{H(P)}{P\cdot\mathbf e_\theta}.
\end{equation}
\end{theorem}
\begin{proof}
Put $r=R_g(\theta)$. By \eqref{eq:effective-action},
\[
 0=J_g(r\mathbf e_\theta,1)
 =\max_{P\ge0}\{rP\cdot\mathbf e_\theta-\overline H_g(P)\}.
\]
Since $\overline H_g\ge1$, every maximizer satisfies
$P\cdot\mathbf e_\theta>0$. Dividing the inequality
$rP\cdot\mathbf e_\theta\le\overline H_g(P)$ by
$P\cdot\mathbf e_\theta$ whenever it is positive gives
the first equality in \eqref{eq:directional-speed}, with the minimum
attained at any maximizer. Applying the same argument to
\eqref{eq:commondual} gives the second equality.
\end{proof}

For comparison, consider ordinary diffusion with the same exponential
tail. At $t=1$, replacing $q\ge\kappa(p)$ by $q\ge0$ in
\eqref{eq:commondual} gives
\begin{align}
 J^{\rm KPP}_{\varpi}(X,1)
 &=\max_{\substack{0\le p\le\varpi\\q\ge0}}
 \{px+qy-H(p,q)\}\notag\\
 &=\begin{cases}
 \dfrac{x^2+y^2}{4}-1,&x\le2\varpi,\\[5pt]
 \varpi x+\dfrac{y^2}{4}-1-\varpi^2,&x>2\varpi.
 \end{cases}\label{eq:free-tail}
\end{align}
Indeed, the unique maximizer is
\[
 p=\min\{x/2,\varpi\},\quad q=y/2.
\]
The same action is obtained by setting $s=0$ in \eqref{eq:tail-reduced}.

The speed $R^{\rm KPP}_{\varpi}(\theta)$ is the unique positive root of
$J^{\rm KPP}_{\varpi}(r\mathbf e_\theta,1)=0$ in $r$.
If $\varpi\ge\cos\theta$, the first branch of \eqref{eq:free-tail}
gives $r=2$. If $0<\varpi<\cos\theta$, the action at $r=2$ is
$-(\cos\theta-\varpi)^2<0$, so the root lies on the second branch
and satisfies
\[
 \frac{r^2\sin^2\theta}{4}+\varpi r\cos\theta=1+\varpi^2.
\]
Solving for $r$ gives
\begin{equation}\label{eq:kpp-speed}
 R^{\rm KPP}_{\varpi}(\theta)=
 \begin{cases}
 \dfrac{2(1+\varpi^2)}
 {\varpi\cos\theta+\sqrt{\varpi^2+\sin^2\theta}},
 &0<\varpi<\cos\theta,\\[6pt]
 2,&\varpi\ge\cos\theta.
 \end{cases}
\end{equation}
Since $J_{\varpi}(X,1)\le J^{\rm KPP}_{\varpi}(X,1)$ by \eqref{eq:commondual}
and \eqref{eq:free-tail}, we have
$R_{\varpi}(\theta)\ge R^{\rm KPP}_{\varpi}(\theta)$.

For $\theta\in[0,\pi/2]$, let $p_*(\theta)$ be the tangential momentum
at the corresponding point of the compact front. We write
\[
 p_*(\theta)=J_x(R_0(\theta)\mathbf e_\theta,1),\quad p_*=p_*(0).
\]
For $a>2\alpha$, this agrees with \eqref{eq:corner}.

\begin{theorem}[Classification of directional speeds]\label{th:tails}
Assume \eqref{eq:tails} and let $\theta\in[0,\pi/2]$.
\begin{enumerate}[label=\textup{(\roman*)},leftmargin=*,nosep]
\item\label{speed:disk} If $a\le2\alpha$, then
\[
 R_0(\theta)=2,\quad
 R_{\varpi}(\theta)=R^{\rm KPP}_{\varpi}(\theta).
\]

\item\label{speed:enhanced} Suppose $a>2\alpha$ and let $\theta_0$ be
the critical angle in \eqref{theta0}.
\begin{enumerate}[label=\textup{(\alph*)},leftmargin=*,nosep]
\item If $\theta_0\le\theta\le\pi/2$, then
\[
 R_0(\theta)=2,\quad R_{\varpi}(\theta)=R^{\rm KPP}_{\varpi}(\theta).
\]

\item If $0\le\theta<\theta_0$, the largest decay rate for which the
KPP minimizer satisfies the road constraint is the unique
$p=p_c(\theta)\in[p_c,p_*(\theta))$ solving
\begin{equation}\label{eq:road-cutoff}
 2\kappa(p)= R^{\rm KPP}_p(\theta)\sin\theta.
\end{equation}
We have $p_c\le p_c(\theta)<p_*(\theta)<\cos\theta$ and
\begin{equation}\label{eq:tailspeed}
 R_{\varpi}(\theta)=
 \begin{cases}
 R^{\rm KPP}_{\varpi}(\theta),&0<\varpi\le p_c(\theta),\\[4pt]
 \dfrac{\Hr(\varpi)}{\varpi\cos\theta+\kappa(\varpi)\sin\theta},
 &p_c(\theta)<\varpi<p_*(\theta),\\[7pt]
 R_0(\theta),&\varpi\ge p_*(\theta).
 \end{cases}
\end{equation}
In these directions $R_{\varpi}(\theta)>R^{\rm KPP}_{\varpi}(\theta)$
if and only if $\varpi>p_c(\theta)$.
\end{enumerate}
\end{enumerate}
\end{theorem}
\begin{proof}
Fix $\theta\in[0,\pi/2]$ and suppress $\theta$ in the speeds.
In each minimum below we require $P=(p,q)$ to satisfy
$P\cdot\mathbf e_\theta>0$. By Theorem~\ref{th:speed} and
the same argument applied to \eqref{eq:free-tail},
\begin{align*}
 R^{\rm KPP}_{\varpi}
 &=\min_{\substack{0\le p\le\varpi\\q\ge0}}\frac{H(P)}{P\cdot\mathbf e_\theta},\quad
 R_0=\min_{\substack{p\ge0\\q\ge\kappa(p)}}\frac{H(P)}{P\cdot\mathbf e_\theta},\\
 R_{\varpi}
 &=\min_{\substack{0\le p\le\varpi\\q\ge\kappa(p)}}\frac{H(P)}{P\cdot\mathbf e_\theta}.
\end{align*}
Since the third feasible set is the intersection of the first two,
\[
 R_{\varpi}\ge\max\{R^{\rm KPP}_{\varpi},R_0\},
\]
with equality for either reference speed precisely when its minimizing
pair satisfies both constraints.

Let $s_0$ denote the optimal local time for $J(R_0\mathbf e_\theta,1)$.
Each reference speed is attained at the unique maximizer of the
corresponding dual formula at its front point.
By \eqref{eq:free-tail}, \eqref{eq:kpp-speed} and \eqref{eq:grad},
the two minimizing pairs are
\begin{align*}
 p^{\rm KPP}&=\min\{\varpi,\cos\theta\},&
 q^{\rm KPP}&=\tfrac12 R^{\rm KPP}_{\varpi}\sin\theta,\\
 p_*(\theta)&=\frac{R_0\cos\theta}{2D_{s_0}},&
 q_*(\theta)&=\frac{R_0\sin\theta+s_0}{2(1-\beta s_0)}.
\end{align*}

\smallskip\noindent\textbf{Case 1. $a\le2\alpha$, or $a>2\alpha$ and $\theta\ge\theta_0$.}
By Theorem~\ref{th:main}, $R_0=2$. Taking $s=0$ in \eqref{eq:fixed-action}
already gives zero, so $s_0=0$ and $D_{s_0}=1$. Hence
\[
 p_*(\theta)=\cos\theta,\quad \kappa(p_*(\theta))\le q_*(\theta)=\sin\theta.
\]
For every $\varpi>0$, we have $p^{\rm KPP}\le p_*(\theta)$ and
\[
\kappa(p^{\rm KPP})
\le\kappa(p_*(\theta))
\le q_*(\theta)
=\sin\theta
\le\frac{R_\varpi^{\rm KPP}(\theta)}2\sin\theta
=q^{\rm KPP}.
\]
Thus $(p^{\rm KPP}, q^{\rm KPP})$ satisfies the constraints for $R_{\varpi}$, so $R_{\varpi}=R^{\rm KPP}_{\varpi}$.

\smallskip\noindent\textbf{Case 2. $a>2\alpha$ and $0\le\theta<\theta_0$.}
Now $R_0>2$ by Theorem~\ref{th:main}. Since $s=0$ gives $R_0^2/4-1>0$ at the compact front, we have $s_0>0$.
Since $p_*(\theta)>0$ and $q_*(\theta)>0$, \eqref{eq:stat},
Lemma~\ref{le:road-properties}\ref{road:equality} and \eqref{eq:zero} give
\[
 q_*(\theta)=\kappa(p_*(\theta))>\tfrac12 R_0\sin\theta\ge\sin\theta,
\]
and
\[
(1-\beta s_0)(1-p_*(\theta)^2-q_*(\theta)^2)=bs_0p_*(\theta)^2>0.
\]
By Lemma~\ref{le:road-properties}\ref{road:threshold}, $p_*(\theta)>p_c$.
Since $q_*(\theta)>\sin\theta$ and $p_*(\theta)^2+q_*(\theta)^2<1$, we obtain
\[
p_c < p_*(\theta) < \cos\theta.
\]

For $\varpi<p_*(\theta)$ we have $p^{\rm KPP}=\varpi$.
The KPP minimizer is then admissible for $R_\varpi$ precisely when
\[
2\kappa(\varpi) \le R^{\rm KPP}_\varpi \sin \theta.
\]
Let
\[
 f(p,\theta)=2\kappa(p)-R^{\rm KPP}_p(\theta)\sin\theta.
\]
On $[p_c,p_*(\theta)]$, $\kappa$ increases strictly by
Lemma~\ref{le:road-properties}\ref{road:threshold}, while
$R^{\rm KPP}_p$ is nonincreasing in $p$ by inclusion of the feasible sets.
Thus $f(\cdot,\theta)$ is continuous and strictly increasing.
Since $\kappa(p_c)=0$ and $R^{\rm KPP}_{p_*(\theta)}\le R_{p_*(\theta)}=R_0$,
we have
\[
 f(p_c,\theta)\le0,\quad
 f(p_*(\theta),\theta)\ge 2q_*(\theta)-R_0\sin\theta>0.
\]
Here $R_{p_*(\theta)}=R_0$ because the compact minimizer satisfies
$p\le p_*(\theta)$. By the intermediate value theorem there is a
unique zero $p_c(\theta)\in[p_c,p_*(\theta))$. Since $\kappa=0$ on
$[0,p_c]$, the KPP minimizer is admissible for $0<\varpi\le p_c(\theta)$,
giving $R_\varpi=R^{\rm KPP}_\varpi$.

For $\varpi\ge p_*(\theta)$ the compact minimizer is admissible, whereas
$p^{\rm KPP}\ge p_*(\theta)$ and
$q^{\rm KPP}\le R^{\rm KPP}_{p_*(\theta)}\sin\theta/2<\kappa(p_*(\theta))$.
Thus $R_\varpi=R_0>R^{\rm KPP}_\varpi$.

Finally, if $p_c(\theta)<\varpi<p_*(\theta)$, then $f(\varpi,\theta)>0$
and neither reference minimizer is admissible. Hence
\[
 R_{\varpi}>\max\{R_0,R^{\rm KPP}_{\varpi}\}.
\]
Thus at $X=(x,y)=R_{\varpi}\mathbf e_\theta$ we have
\[
 J_{\varpi}(X,1)=0<\min\{J(X,1),J^{\rm KPP}_{\varpi}(X,1)\}.
\]
Choosing $\xi=0$ in \eqref{eq:tailcost} gives $J(X,1)$, while choosing
$s=0$ in \eqref{eq:tail-reduced} gives $J^{\rm KPP}_{\varpi}(X,1)$.
It follows that $\xi^*>0$ and $s^*>0$. By Proposition~\ref{pr:tail-path}
and Lemma~\ref{le:tail-time}\ref{tail-time:dual}, the maximizing pair in
\eqref{eq:modes} at $(x-\xi^*,y,1)$ is $(\varpi,\kappa(\varpi))$.
Hence
\[
 0=\varpi\xi^*+J(x-\xi^*,y,1)
 =R_{\varpi}\big(\varpi\cos\theta+\kappa(\varpi)\sin\theta\big)-\Hr(\varpi),
\]
which gives the middle branch of \eqref{eq:tailspeed}.
\end{proof}

\begin{remark}[Horizontal spreading speed]\label{rem:horizontal-speed}
Setting $\theta=0$ in Theorem~\ref{th:tails} and \eqref{eq:kpp-speed}
gives the horizontal spreading speed. If $a\le2\alpha$, then
$R_0(0)=2$ and
\[
 R_{\varpi}(0)=
 \begin{cases}
 \varpi+1/\varpi,&0<\varpi<1,\\
 2,&\varpi\ge1.
 \end{cases}
\]
If $a>2\alpha$, then $p_c(0)=p_c$ by \eqref{eq:road-cutoff}. By
Theorem~\ref{th:main}\ref{spread:enhanced}, \eqref{eq:tailspeed} reduces to
\[
 R_{\varpi}(0)=
 \begin{cases}
 \varpi+\dfrac{1}{\varpi},&0<\varpi\le p_c,\\[6pt]
 \dfrac{1+\varpi^2+\kappa(\varpi)^2}{\varpi},&p_c<\varpi<p_*,\\[8pt]
 \dfrac{1+p_*^2+\kappa(p_*)^2}{p_*},&\varpi\ge p_*.
 \end{cases}
\]
\end{remark}

\subsection{Critical decay rates and classification of fronts}\label{sec:rates}

Theorem~\ref{th:tails} identifies two directional thresholds.
For $a>2\alpha$ and $0\le\theta<\theta_0$, the KPP minimizer satisfies
the road constraint exactly when $\varpi\le p_c(\theta)$.
In every direction, the minimizer for compactly supported data satisfies
the initial constraint exactly when $\varpi\ge p_*(\theta)$.
The least decay rate for which this holds in every direction is
\[
 p^*:=\max_{0\le\theta\le\pi/2}p_*(\theta).
\]

\begin{theorem}[Ordering of the critical decay rates]\label{th:rate-order}
The critical decay rates satisfy
\[
 \begin{cases}
 p_*=p^*=1<p_c,&a<2\alpha,\\
 p_c=p_*=p^*=1,&a=2\alpha,\\
 0<p_c<p_*<p^*<1,&a>2\alpha.
 \end{cases}
\]
\end{theorem}

For $a>2\alpha$, the two directional thresholds meet at the critical
angle, where $p_c(\theta_0)$ denotes the continuous extension of $p_c(\theta)$.
\begin{equation}\label{eq:tail-threshold}
 p_c(\theta_0)=p_*(\theta_0)=p^*=\cos\theta_0.
\end{equation}

Write $x=F_{\varpi}(y)$ and $x=F_0(y)$, $0\le y\le2$, for the
first-quadrant fronts of $\Omega_{\varpi}$ and $\Omega_0$, respectively.
We obtain the front directly from Theorem~\ref{th:tails} by setting
\begin{equation}\label{eq:tail-section}
 x=R_{\varpi}(\theta)\cos\theta,\quad y=R_{\varpi}(\theta)\sin\theta.
\end{equation}
For comparison, let $\Omega^{\rm KPP}_{\varpi}$ be the expansion shape
without the road, with radial function $R^{\rm KPP}_{\varpi}$.
Its boundary is the circle of radius two if $\varpi\ge1$.
For $0<\varpi<1$, substituting the free speed
\eqref{eq:kpp-speed} in place of $R_{\varpi}$ in \eqref{eq:tail-section}
gives the first-quadrant boundary $x=F^{\rm KPP}_{\varpi}(y)$, where
\begin{equation}\label{eq:kpp-front}
 F^{\rm KPP}_{\varpi}(y)=
 \begin{cases}
 \dfrac{1+\varpi^2-y^2/4}{\varpi},&0\le y\le2\sqrt{1-\varpi^2},\\[5pt]
 \sqrt{4-y^2},&2\sqrt{1-\varpi^2}\le y\le2.
 \end{cases}
\end{equation}
The two arcs meet tangentially at $(2\varpi,2\sqrt{1-\varpi^2})$.
If $a\le2\alpha$, Theorem~\ref{th:tails}\ref{speed:disk} gives
$\Omega_{\varpi}=\Omega^{\rm KPP}_{\varpi}$ for every $\varpi>0$.

\begin{theorem}[Classification of fronts for exponential tails]\label{th:tail-shape}
Assume \eqref{eq:tails} and $a>2\alpha$.
\begin{enumerate}[label=\textup{(\roman*)},leftmargin=*,nosep]
\item\label{front:free} If $0<\varpi\le p_c$, then
$\Omega_{\varpi}=\Omega^{\rm KPP}_{\varpi}$.
\item\label{front:intermediate} If $p_c<\varpi<p^*$, the front contains a line
segment and is given by
\begin{equation}\label{eq:tail-front}
 F_{\varpi}(y)=
 \begin{cases}
 F_0(y),&0\le y<y_1,\\[3pt]
 \dfrac{\Hr(\varpi)-\kappa(\varpi)y}{\varpi},&y_1\le y\le y_2,\\[6pt]
 F^{\rm KPP}_{\varpi}(y),&y_2<y\le2,
 \end{cases}
\end{equation}
where
\begin{equation}\label{eq:tail-heights}
 y_1=\frac{\pos{(1+2b\kappa(\varpi))\varpi^2+\kappa(\varpi)^2-1}}{\kappa(\varpi)+2\beta},\quad
 y_2=2\kappa(\varpi).
\end{equation}
We have $0\le y_1<y_2<2$, with $y_1=0$ if and only if $\varpi\le p_*$. The pieces meet tangentially for $y>0$.
\item\label{front:compact} If $\varpi\ge p^*$, then
$\Omega_{\varpi}=\Omega_0$.
\end{enumerate}
\end{theorem}

\begin{remark}[Optimal starting point on the road]\label{rem:tail-cutoff}
Assume $a>2\alpha$ and $0<\varpi<p^*$. Let $(\xi^*(y),0)$ be the optimal
starting point for $(F_{\varpi}(y),y)$ at $t=1$. Set $y_1=0$ for
$\varpi\le p_c$ and use \eqref{eq:tail-heights} otherwise.
We have $\xi^*(0)>0$ if and only if $\varpi<p_*$. For $0<y<2$,
\begin{equation}\label{eq:tail-cutoff}
 \xi^*(y)>0\quad\Longleftrightarrow\quad F_{\varpi}(y)>F_0(y)
 \quad\Longleftrightarrow\quad y_1<y<2\sqrt{1-\varpi^2}.
\end{equation}
Indeed, by uniqueness of the minimizing pair, $\xi^*(y)=0$ exactly where the two fronts coincide. By Proposition~\ref{pr:tail-path}, $\xi^*(y)=(F_{\varpi}(y)-2\varpi D_{s^*})_+$. If $\varpi>p_c$, set $q=\kappa(\varpi)$. On the line segment in \eqref{eq:tail-front}, substitution of $s^*=(2q-y)/(1+2\beta q)$ from Lemma~\ref{le:tail-time} and use of \eqref{eq:kappa} give
\[
 \frac{\dd\xi^*}{\dd y}=\frac{q+2\beta}{\varpi(1+2\beta q)}>0,\quad y_1<y<y_2.
\]
On the KPP parabola, $s^*=0$ and $\dd\xi^*/\dd y=-y/(2\varpi)<0$ for $2\kappa(\varpi)<y<2\sqrt{1-\varpi^2}$. On the compact and circular arcs the starting point is the origin. Thus $\xi^*$ attains its unique maximum at $y=2\kappa(\varpi)$, with
\[
 \xi^*(2\kappa(\varpi))=\frac{1-\varpi^2-\kappa(\varpi)^2}{\varpi}.
\]
\end{remark}

Table~\ref{tab:decay-rates} compares the front with the compact front and with the KPP front for the same tail in the absence of the road. For $\theta\ge\theta_0$ the speed is $R^{\rm KPP}_\varpi(\theta)$.

\begin{table}[H]
\centering
\hypersetup{linkcolor=black}
\caption{Global and directional decay thresholds for $a>2\alpha$.}
\label{tab:decay-rates}
\smallskip
\small
\setlength{\tabcolsep}{3pt}
\renewcommand{\arraystretch}{1.25}
\begin{tabular*}{\linewidth}{@{\extracolsep{\fill}}lll@{}}
\hline
\textbf{Decay rate} & \textbf{Global front (increasing height)} & \textbf{Horizontal speed}\\
\hline
$0<\varpi\le p_c$ & KPP front & $R_\varpi(0)=R^{\rm KPP}_\varpi(0)$\\
$p_c<\varpi<p_*$ & Line segment, KPP arcs & $R_\varpi(0)>R_0(0)$\\
$p_*\le\varpi<p^*$ & Compact arc, line segment, KPP arcs & $R_\varpi(0)=R_0(0)$\\
$\varpi\ge p^*$ & Compact front & $R_\varpi(0)=R_0(0)$\\
\hline
\textbf{Decay rate} & \textbf{Front point for $0\le\theta<\theta_0$} & \textbf{Directional speed}\\
\hline
$0<\varpi\le p_c(\theta)$ & On the KPP front & $R^{\rm KPP}_\varpi(\theta)$\\
$p_c(\theta)<\varpi<p_*(\theta)$ & On the line segment & Middle branch of \eqref{eq:tailspeed}\\
$\varpi\ge p_*(\theta)$ & On the compact front & $R_0(\theta)$\\
\hline
\end{tabular*}
\par\smallskip
\parbox{\linewidth}{At $\varpi=p_*$, the compact arc reduces to the horizontal tip.}
\end{table}

\begin{figure}[H]
\centering
\hypersetup{linkcolor=black}
\begin{tikzpicture}[x=1.16cm,y=1.16cm,>=stealth,font=\footnotesize,
  axis/.style={line width=.3pt},reference/.style={line width=.4pt},
  enhanced/.style={line width=1.35pt,solid},
  straight/.style={line width=1.15pt,dash pattern=on 3.2pt off 1.65pt},
  parabolic/.style={line width=1.05pt,line cap=round,
    dash pattern=on 4.2pt off 2pt on 0pt off 2pt},
  circular/.style={line width=1.2pt,line cap=round,dash pattern=on 0pt off 2.5pt}]
 \foreach \panel/\rate/\speed/\dx/\dy in
   {a/0.28/3.851/0/3.45,b/0.40/3.000/5.15/3.45,
    c/0.48/2.944/0/0,d/0.65/2.944/5.15/0}{
  \begin{scope}[shift={(\dx,\dy)}]
   \node[anchor=west,inner sep=0pt] at (-.20,2.7)
     {\textbf{(\panel)}\enspace $\varpi=\rate$};
   \node[anchor=east,inner sep=0pt] at (4.28,2.7) {$R_\varpi(0)\simeq\speed$};
   \draw[->,axis] (0,0)--(4.14,0) node[right] {$x$};
   \draw[->,axis] (0,0)--(0,2.26) node[above] {$y$};
   \node[below left,inner sep=2pt] at (0,0) {$0$};
   \foreach \tick in {1,2,3,4}
    \draw[axis] (\tick,0)--++(0,-.055) node[below,inner sep=1.5pt] {$\tick$};
   \foreach \tick in {1,2}
    \draw[axis] (0,\tick)--++(-.055,0) node[left,inner sep=1.5pt] {$\tick$};
   \pgfmathsetmacro{\pEnd}{min(\rate,0.6)}
   \pgfmathsetmacro{\ya}{max(0,10*\pEnd*\pEnd-2)}
   \pgfmathsetmacro{\yb}{max(0,6*\pEnd-2)}
   \pgfmathsetmacro{\yc}{2*sqrt(1-\pEnd*\pEnd)}
   \pgfmathsetmacro{\xa}{20*\pEnd-6-3*\ya}
   \pgfmathsetmacro{\xb}{(1+\pEnd*\pEnd-\yb*\yb/4)/\pEnd}
   \ifdim\rate pt<.60pt
    \draw[reference,domain=\ya:1.6,samples=60,variable=\h]
     plot ({2*sqrt(10*(\h+2))-6-3*\h},\h)
     arc ({acos(.6)}:{acos(\pEnd)}:2);
   \fi
   \ifdim\ya pt>0pt
    \draw[enhanced,domain=0:\ya,samples=50,variable=\h]
     plot ({2*sqrt(10*(\h+2))-6-3*\h},\h);
   \fi
   \ifdim\rate pt<.60pt
    \ifdim\yb pt>0pt
     \draw[straight] ({\xb+(\yb-\ya)*\yb/(2*\pEnd)},\ya)--(\xb,\yb);
    \fi
    \draw[parabolic,domain=\yb:\yc,samples=48,variable=\h]
     plot ({(1+\pEnd*\pEnd-\h*\h/4)/\pEnd},\h);
   \fi
   \draw[circular] ({2*\pEnd},\yc) arc ({acos(\pEnd)}:90:2);
   \fill ({2*\pEnd},\yc) circle (1.55pt);
   \ifdim\rate pt<.60pt
    \ifdim\ya pt>0pt \fill (\xa,\ya) circle (1.55pt); \fi
    \ifdim\yb pt>0pt \fill (\xb,\yb) circle (1.55pt); \fi
   \fi
  \end{scope}
 }
 \foreach \xpos/\linetype/\name in {-.18/enhanced/Enhanced arc,2.68/straight/Line segment,
   5.57/parabolic/Parabola,7.99/circular/Circle}{
  \draw[\linetype] (\xpos,-.72)--++(.69,0) node[right] {\name};
 }
\end{tikzpicture}
\caption{First-quadrant fronts for $a=10$ and $\alpha=\mu=\nu=1$.
Panels (a)--(d) follow the four global regimes in Table~\ref{tab:decay-rates}.
Dots mark junctions. The thin solid curve shows the compact front
where it differs from the plotted front. Panels (c) and (d) have the
same horizontal speed, but the front in (c) extends farther in some
oblique directions.}
\label{fig:tail-fronts}
\end{figure}
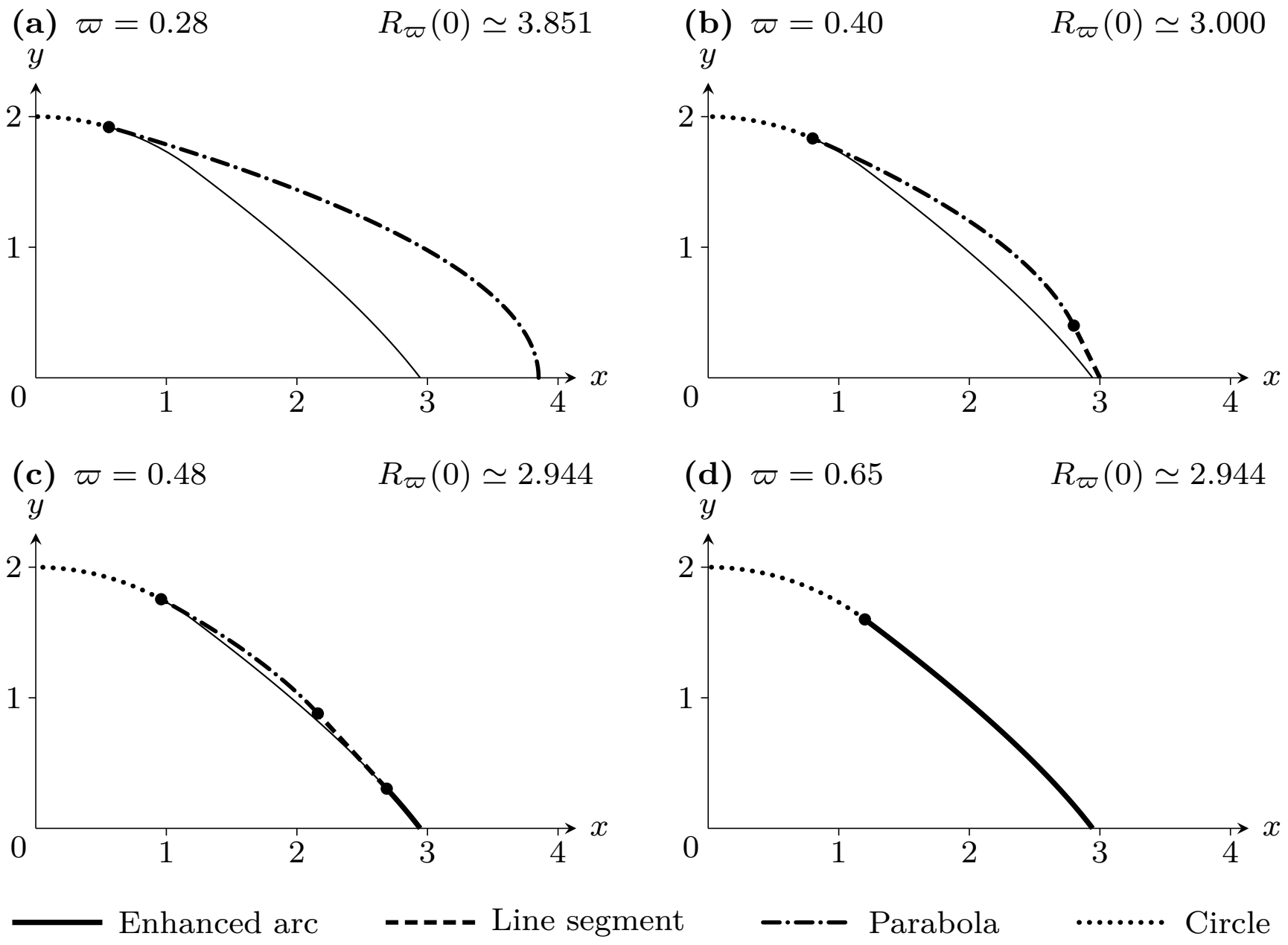

As $\varpi$ increases past $p_c$, a line segment appears at the road.
Its lower endpoint moves off the road when $\varpi$ exceeds $p_*$.
For $p_*\le\varpi<p^*$, the horizontal speed equals $R_0(0)$,
yet the front extends beyond the compact front between the lower
endpoint of the segment and the point where the KPP parabola meets
the circle. As $\varpi$ increases to $p^*$, the line segment and
the parabolic arc shrink to the same point at height $2\sin\theta_0$.

For the parameters in Figure~\ref{fig:tail-fronts}, we have
$b=5$, $\beta=1/2$ and $\kappa(p)=(3p-1)_+$ for $p\ge0$. Thus
\[
 p_c=\frac13,\quad p_*=\frac1{\sqrt5},\quad
 p^*=\frac35,\quad R_0(0)=4\sqrt5-6.
\]
In Figure~\ref{fig:tail-fronts}(c), $\varpi=0.48$. The line segment
joins the compact front at $y_1=10\varpi^2-2=0.304$ and the KPP
parabola at $y_2=0.88$. The parabola is tangent to the circle at height $2\sqrt{1-\varpi^2}\simeq1.755$.

For $a>2\alpha$, the functions $p_c(\theta)$ and $p_*(\theta)$ increase
continuously and strictly on $[0,\theta_0]$ from $p_c$ and $p_*$,
respectively, to the common value $p^*$ in \eqref{eq:tail-threshold}. For $0\le\theta<\theta_0$,
we have $p_c(\theta)<p_*(\theta)$. On $[\theta_0,\pi/2]$,
$p_*(\theta)=\cos\theta$.

\begin{figure}[H]
\centering
\hypersetup{linkcolor=black}
\begin{tikzpicture}[x=1cm,y=1cm,>=stealth,font=\small,
  guide/.style={line width=.35pt,densely dotted},
  upper/.style={solid,line width=1.05pt},
  lower/.style={line width=.95pt,dash pattern=on 4pt off 1.8pt}]
 \def\topcurve{plot[domain=.4472135955:.6,samples=65,variable=\u]
   ({9.4*atan((10*\u*\u-2)/(20*\u-30*\u*\u))/acos(.6)},{12.2*(\u-.28)})}
 \def\bottomcurve{plot[domain=.3333333333:.6,samples=65,variable=\u]
   ({9.4*atan((6*\u-2)/(6-8*\u))/acos(.6)},{12.2*(\u-.28)})}
 \draw[guide] (0,3.904) -- (9.4,3.904) -- (9.4,0);
 \draw[->] (0,0) -- (10.12,0) node[right] {$\theta$};
 \draw[->] (0,0) -- (0,4.59) node[above] {$\varpi$};
 \node[below] at (0,0) {$0$};
 \node[below] at (9.4,0) {$\theta_0$};
 \draw[upper] \topcurve;
 \draw[lower] \bottomcurve;
 \foreach \h/\lab in {.65067/p_c,2.04/p_*,3.904/p^*}
   \draw (0,\h) -- (-.08,\h) node[left] {$\lab$};
 \foreach \xx/\yy in {0/.65067,0/2.04,9.4/3.904}
   \fill (\xx,\yy) circle (1.45pt);
 \draw[line width=.4pt] (0,2.44) -- (9.4,2.44) node[right] {$0.48$};
 \foreach \xx in {1.1416,3.92176}{
   \draw[guide] (\xx,0) -- (\xx,2.44);
   \fill (\xx,2.44) circle (1.65pt);
 }
 \node at (1.85,3.33) {Compact front};
 \node[rotate=21,inner sep=1pt] at (2.12,2.03) {Line segment};
 \node at (6.6,1.2) {KPP front};
 \node[rotate=9] at (5.45,3.64) {$p_*(\theta)$};
 \node[rotate=15] at (6.78,2.97) {$p_c(\theta)$};
\end{tikzpicture}
\caption{Directional thresholds for the parameters in Figure~\ref{fig:tail-fronts}.
The solid curve is $p_*(\theta)$ and the dashed curve is $p_c(\theta)$.
The marked intersections give the two junction directions for $\varpi=0.48$.}
\label{fig:thresholds}
\end{figure}
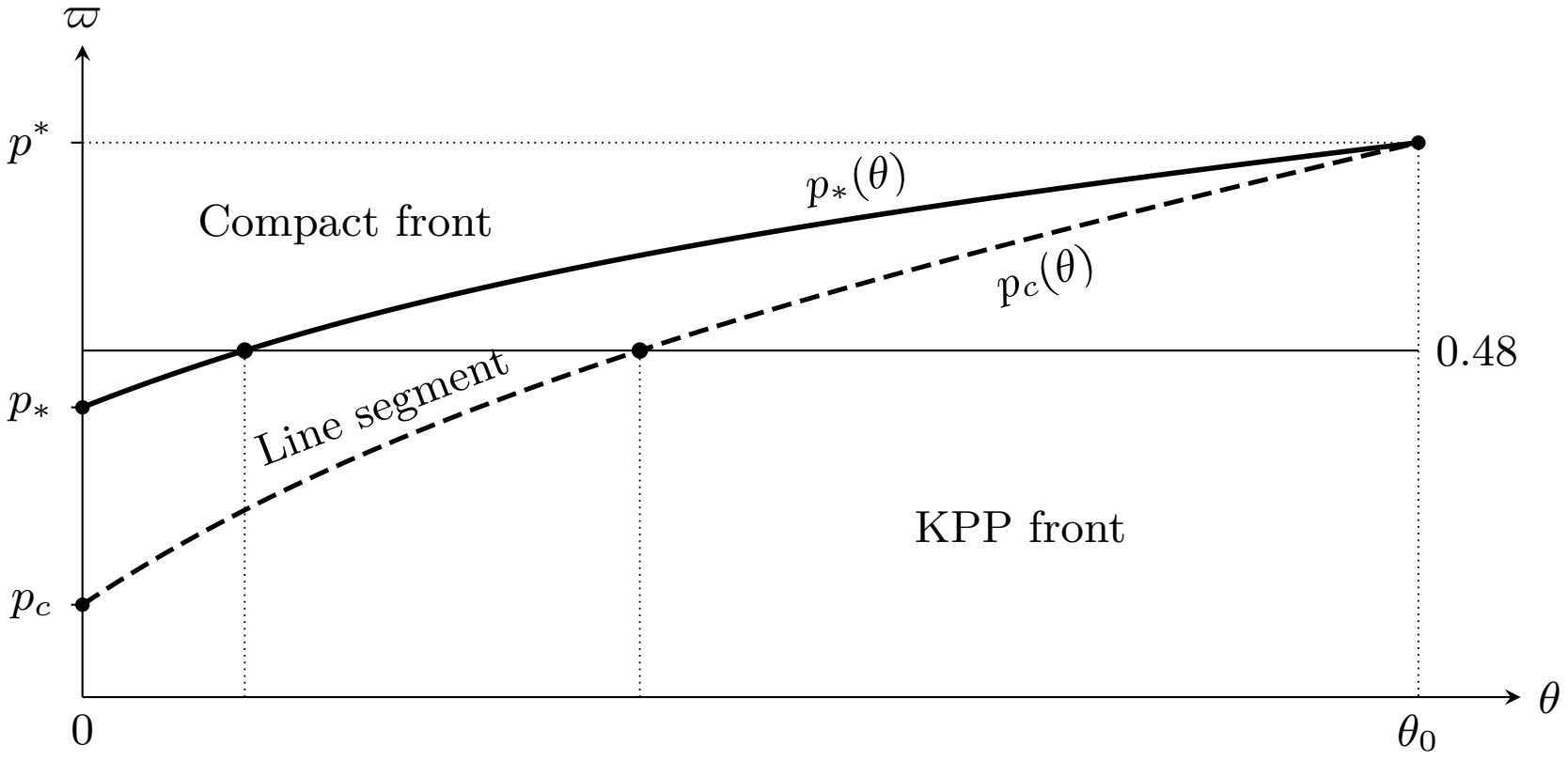

Figure~\ref{fig:thresholds} explains the two ends of the line segment
in Figure~\ref{fig:tail-fronts}(c). As $\theta$ increases at fixed
$\varpi=0.48$, the horizontal line crosses $p_*(\theta)$ and then
$p_c(\theta)$. Between the crossings, both constraints hold with
equality, giving the straight portion of the front.

\subsection{Proofs}\label{sec:front-proofs}

\begin{proof}[Proof of Theorem~\ref{th:main}]
\textbf{Step 1. Strict convexity.}
The radial representation and the symmetries of $R_0$ follow from the symmetry of $\Omega_0$ about both axes and the uniqueness of the zero on each ray. Since $\Omega_0$ is convex, it suffices to rule out nontrivial line segments in $\partial\Omega_0$.

By symmetry, either such a segment or its reflection across the $x$-axis contains a nontrivial subsegment in the closed upper half-plane. Let $X_i=(x_i,y_i)\in\partial\Omega_0$ with $y_i\ge0$ for $i=1,2$. Suppose that $X_\lambda=\lambda X_1+(1-\lambda)X_2\in\partial\Omega_0$ for some $0<\lambda<1$.
Let $(p,q)$ maximize \eqref{eq:modes} at $(X_\lambda,1)$ and set $F(X)=px+qy-H(p,q)$. Since $F$ is affine,
\begin{align*}
 0=F(X_\lambda)&=\lambda F(X_1)+(1-\lambda)F(X_2)\\
 &\le\lambda J(X_1,1)+(1-\lambda)J(X_2,1)=0.
\end{align*}
Thus $(p,q)$ maximizes at both endpoints. 

For $i=1,2$, set $s_i^*=s^*(X_i,1)$ and $\sigma_i^*=1-\beta s_i^*$. By Proposition~\ref{pr:modes} and \eqref{eq:grad},
\[
 p=J_x(x_i,y_i,1)=\frac{x_i}{2(\sigma_i^*+bs_i^*)},\qquad
 q=J_z(x_i,y_i,1)=\frac{y_i+s_i^*}{2\sigma_i^*}.
\]
By \eqref{eq:zero}, both $s_i^*$ equal $(1-p^2-q^2)/(q+2\beta)$. Hence $\sigma_1^*=\sigma_2^*$ and \eqref{eq:grad} gives $X_1=X_2$, proving strict convexity.

\smallskip\noindent\textbf{Step 2. The critical angle and directional spreading speeds.}
In \eqref{phi} with $X=r\mathbf{e}_\theta$ and $t=1$, the choice $s=0$ gives $r^2/4-1$. Thus, by uniqueness of the minimizer and \eqref{eq:activation}, for $0\le\theta\le\pi/2$ we have
\begin{align}
 R_0(\theta)>2&\iff J(2\mathbf{e}_\theta,1)<0\notag\\
 &\iff s^*(2\mathbf{e}_\theta,1)>0\notag\\
 &\iff b\sin^2\theta+\sin\theta<b-2\beta.\label{eq:angle}
\end{align}
For $a\le2\alpha$ this never occurs, so $R_0(\theta)=2$ throughout the first quadrant.
For $a>2\alpha$, the left-hand side of the inequality in \eqref{eq:angle} increases strictly from $0$ to $b+1$, so equality holds at the unique angle $\theta_0$ given by \eqref{theta0}.

Assume $a>2\alpha$ and write $X=(x,y)=R_0(\theta)\mathbf{e}_\theta$ in the first quadrant.
For $0\le\theta<\theta_0$, the choice $s=0$ in \eqref{phi} gives $R_0(\theta)^2/4-1>0=J(X,1)$, so $s^*(X,1)>0$.
By \eqref{eq:grad},
\[
 R_0(\theta)\mathbf{e}_\theta=(2(\sigma^*+bs^*)p,2\sigma^*q-s^*).
\]
For fixed $\theta\in(0,\pi/2)$, the radial derivative of $J(\cdot,1)$ at $X$ is, by \eqref{eq:grad} and \eqref{eq:modes},
\[
 \left.\frac{\dd}{\dd r}J(r\mathbf{e}_\theta,1)\right|_{r=R_0(\theta)}
 =p\cos\theta+q\sin\theta
 =\frac{px+qy}{R_0(\theta)}=\frac{H(p,q)}{R_0(\theta)}>0.
\]
Thus $R_0$ is differentiable on $(0,\pi/2)$ by the implicit function theorem. Differentiating $J(R_0(\theta)\mathbf{e}_\theta,1)=0$ with respect to $\theta$ gives
\[
 0=\frac{R_0'(\theta)}{R_0(\theta)}(px+qy)+xq-yp
  =\frac{R_0'(\theta)}{R_0(\theta)}H(p,q)+ps^*(1+2bq).
\]
Therefore
\[
 R_0'(\theta)=-\frac{R_0(\theta)ps^*(1+2bq)}{H(p,q)},\quad 0<\theta<\pi/2.
\]
Hence $R_0'<0$ on $(0,\theta_0)$, while $R_0(\theta)=2$ on $[\theta_0,\pi/2]$. In particular, $R_0'(\theta_0)=0$, so the enhanced arc meets the circle
of radius two tangentially at $2\mathbf{e}_{\theta_0}$.

\smallskip\noindent\textbf{Step 3. Corners at the horizontal tips.}
At $(R_0(0),0)$ the momenta in \eqref{eq:corner} are positive by \eqref{eq:grad} and $s^*>0$. Since $J(R_0(0),0,1)=0$, the road formula in Theorem~\ref{th:explicit} gives
\[
 \Hr(p)\ge R_0(0)p,\quad p\in\bbR,\qquad \Hr(p_*)=R_0(0)p_*.
\]
By strict convexity of $\Hr$ (Lemma~\ref{le:ham}), equality holds only at $p=p_*$. The unique positive solution of $H(p_*,q)=\Hr(p_*)$ is $q_*=\kappa(p_*)$, so $p_*>p_c$.
By \eqref{eq:corner}, the outward unit normal to the upper arc at the right tip is $\nu_+=(p_*,q_*)/\sqrt{p_*^2+q_*^2}$.
Reflection across the road gives the lower normal, so the interior angle at either tip is $\pi-2\arctan(q_*/p_*)=2\arctan(p_*/q_*)$. See Figure~\ref{fig:shape}(b).
\end{proof}

\begin{proof}[Proof of Lemma~\ref{le:tail-time}]
By symmetry, it suffices to consider the closed first quadrant $x\ge0$, $y\ge0$. In this case $\xi_s=(x-2\varpi D_s)_+$. Direct computation gives
\[
 \Phi'(s)=q(s)+\beta(1+q(s)^2)-(b-\beta)p(s)^2,
\]
where
\[
 p(s)=\frac{x-\xi_s}{2D_s}
 =\min\left\{\varpi,\frac{x}{2D_s}\right\},\quad
 q(s)=\frac{y+s}{2\sigma}.
\]
The term $-(b-\beta)p(s)^2$ is nondecreasing for either sign of
$b-\beta$, while $q(s)$ increases strictly to $+\infty$ as $s\to t/\beta$.
Thus $\Phi'$ increases strictly to $+\infty$, so $\Phi$ is strictly
convex and has a unique minimizer $s^*$.

We have $s^*>0$ precisely when $\Phi'(0)<0$. Substituting
\[
 p(0)=\min\left\{\varpi,\frac{x}{2t}\right\},\quad
 q(0)=\frac{y}{2t}
\]
into this inequality and multiplying by $4t^2$ gives the criterion in part~\ref{tail-time:positive}. If $\varpi\le p_c$, then $(b-\beta)p(0)^2\le\beta$ by \eqref{eq:pc}, so $\Phi'(0)\ge0$ and $s^*=0$.

For part~\ref{tail-time:dual}, write $p=p(s^*)$ and $q=q(s^*)$.
If $s^*=0$, then $\Phi'(0)\ge0$ gives $q=y/(2t)\ge\kappa(p)$
by Lemma~\ref{le:road-properties}\ref{road:admissibility}.
If $s^*>0$, then $q>q(0)=y/(2t)\ge0$, so $\Phi'(s^*)=0$ gives
$q=\kappa(p)$ by Lemma~\ref{le:road-properties}\ref{road:equality}.
Substituting $q=\max\{\kappa(p),y/(2t)\}$ into the definition of $q$
gives the stated formula for $s^*$.

Finally, since $|\xi_s|\le |x|$, we have $\Phi(s)\ge s^2/(4\sigma)-t$. The continuity and homogeneity of $s^*$ follow by the same argument as in the proof of Lemma~\ref{le:varphi}.
\end{proof}

\begin{proof}[Proof of Proposition~\ref{pr:tail-path}]
By symmetry, it suffices to consider the closed first quadrant. Translating $\gamma$ by $-(\xi,0)$ leaves $\mathcal A$ unchanged and gives a bijection from $\mathcal U_\xi(X,t)$ onto $\mathcal U((x-\xi,y),t)$. By \eqref{eq:tailcost} and Theorem~\ref{th:path}, the first minimum in \eqref{eq:tail-reduced} equals $J_{\varpi}(X,t)$ and can be written as
\[
 \min_{\substack{\xi\in\bbR\\0\le s<t/\beta}}
 \{\varpi|\xi|+J^s(x-\xi,y,t)\}.
\]
For fixed $s$, replacing $\xi$ by $|\xi|$ cannot increase the cost.
For $\xi\ge0$, completing the square gives
\[
 \varpi\xi+\frac{(x-\xi)^2}{4D_s}
 =\frac{(\xi-x+2\varpi D_s)^2}{4D_s}+\varpi x-\varpi^2D_s.
\]
Thus the unique minimizer is $\xi_s=(x-2\varpi D_s)_+$, and the
minimum is $(x^2-\xi_s^2)/(4D_s)$. Substitution in \eqref{eq:fixed-action}
leaves $\Phi(s)$, proving the second equality in \eqref{eq:tail-reduced}.

Lemma~\ref{le:tail-time} gives the unique minimizing parameters $(\xi^*,s^*)$. The assertion about the path and control now follows from Theorem~\ref{th:path} by translation.
\end{proof}

\begin{proof}[Proof of Theorem~\ref{th:rate-order} and \eqref{eq:tail-threshold}]
By the proof of Theorem~\ref{th:tails}, $p_*(\theta)=\cos\theta$ whenever
$R_0(\theta)=2$. For $a\le2\alpha$ this gives $p_*=p^*=1$, and
\eqref{eq:pc} gives the stated comparison with $p_c$.

Suppose $a>2\alpha$. By \eqref{theta0} and \eqref{eq:kappa},
$\kappa(\cos\theta_0)=\sin\theta_0$. Thus the proof of Theorem~\ref{th:tails}
gives $(p,q)=(p_*(\theta),\kappa(p_*(\theta)))$ as the minimizing pair
for $R_0(\theta)$ throughout $[0,\theta_0]$.
By \eqref{eq:zero}, \eqref{eq:grad} and \eqref{eq:kappa},
\begin{align}
 s^*&=\frac{1-p^2-q^2}{q+2\beta},\notag\\
 y&=2(1-\beta s^*)q-s^*
   =\frac{(1+2bq)p^2+q^2-1}{q+2\beta}.\label{eq:compact-height}
\end{align}
As $p$ increases, $q$ increases and $s^*$ decreases, so $y$ increases
strictly. Since $y$ increases strictly with $\theta$ along the compact
front, $p_*(\theta)$ increases strictly from $p_*>p_c$ to $\cos\theta_0$.
It is continuous by Lemma~\ref{le:varphi}.
Beyond $\theta_0$ it equals $\cos\theta$, hence $p^*=\cos\theta_0<1$.

On $[p_c,p^*]\times[0,\theta_0]$, the function
$f(p,\theta)=2\kappa(p)-R^{\rm KPP}_p(\theta)\sin\theta$
in the proof of Theorem~\ref{th:tails} is continuous and strictly
increasing in $p$. It decreases strictly in $\theta$ since the height
$R^{\rm KPP}_p(\theta)\sin\theta$ increases strictly along \eqref{eq:kpp-front}.
As $f(p_c,0)=f(p^*,\theta_0)=0$, its unique zero $p_c(\theta)$
increases continuously from $p_c$ to $p^*$, proving \eqref{eq:tail-threshold}.
\end{proof}

\begin{proof}[Proof of Theorem~\ref{th:tail-shape}]
Parts~\ref{front:free} and~\ref{front:compact}
follow from Theorem~\ref{th:tails} since $p_c(\theta)\ge p_c$ on
$[0,\theta_0]$ and $p_*(\theta)\le p^*$ in every direction.

Let $p_c<\varpi<p^*$. Both thresholds increase strictly on
$[0,\theta_0]$, and $p_*(\theta)>\varpi$ at the unique angle where
$p_c(\theta)=\varpi$. Thus $p_c(\theta)<\varpi<p_*(\theta)$ holds on
a single nonempty interval. By \eqref{eq:tailspeed} and \eqref{eq:tail-section},
the front agrees with the compact front below this interval and with
the KPP front above it. On the interval it lies on the line
\begin{equation}\label{eq:tail-width}
 \varpi x+\kappa(\varpi)y=\Hr(\varpi).
\end{equation}
At the upper endpoint, \eqref{eq:road-cutoff} gives $y_2=2\kappa(\varpi)$.
Since $\varpi<p^*=\cos\theta_0$ and $\kappa(p^*)=\sin\theta_0$,
we have $y_2<2\sqrt{1-\varpi^2}$.
The KPP parabola \eqref{eq:kpp-front} has slope
$\dd x/\dd y=-\kappa(\varpi)/\varpi$ there.

The lower endpoint lies on the road if $\varpi\le p_*$.
Otherwise $p_*(\theta)=\varpi$, so \eqref{eq:tail-width} is the
supporting tangent to the compact front by \eqref{eq:modes}, and
\eqref{eq:compact-height} gives $y_1$ with $p=\varpi$.
The numerator in \eqref{eq:compact-height} increases strictly with $p$
and vanishes at $p_*$, giving the positive part in \eqref{eq:tail-heights}.
The strict increase of height with angle gives $y_1<y_2$.
\end{proof}
\clearpage
\section{Discussion}\label{sec:discussion}

\subsection{Competition between road diffusion and population growth}\label{sec:diffusivity}

Recall that diffusion and growth jointly determine the classical spreading speed $2\sqrt{df'(0)}$ for the Fisher--KPP equation $u_t=d\Delta u+f(u)$ with compactly supported data. In the model of \cite{HuangPartI}, the population has the full time $t$ to grow. Here the growth term in \eqref{eq:fixed-action} shows that the time available for growth along the optimal path is the effective time $\sigma^*=t-\beta s^*$ defined in Section~\ref{sec:variational}.

Although there is no reaction on the road, the loss of growth time is smaller than the physical duration $t_0$ of the road segment of the optimal path. By \eqref{eq:clock}, only the difference $t_0-\tau_0=\beta s^*$ between its physical and effective durations is deducted from the growth time. For example, suppose $a>2\alpha$ and the initial data have compact support. The optimal path to the horizontal tip $(tR_0(0),0)$ of the front lies entirely on the road by Theorem~\ref{th:path}. Thus $t_0=t$, yet $0<\sigma^*<t$ by Theorem~\ref{th:main} and \eqref{eq:activation}.

We can now see how diffusion along the road competes with population growth. In \eqref{eq:fixed-action}, the time available for growth is $\sigma$ and the horizontal dispersal cost is $x^2/(4D_s)$, where
\[
 \sigma=t-\beta s,\quad D_s=\sigma+bs=t+\left(\frac a\alpha-1\right)\beta s.
\]
For $x\ne0$, increasing $s$ raises the horizontal dispersal cost when $a<\alpha$ and leaves it unchanged when $a=\alpha$. Since increasing $s$ also raises the normal dispersal cost and reduces the time available for growth, $s^*=0$ whenever $a\le\alpha$.

This competition arises only when $a>\alpha$. In this case each unit of growth time lost increases $D_s$ by $a/\alpha-1$. For fixed $t$ and $0<s<t/\beta$, the loss of growth time $\beta s$ is independent of $x$, whereas the saving in horizontal dispersal cost relative to $s=0$ is proportional to $x^2$.

We next determine when the saving in horizontal dispersal cost balances the loss of growth time. Consider a point $(ct,0)$ on the road with $c>0$. The normal dispersal cost $s^2/(4\sigma)$ is of second order in $s$. Thus, for fixed $t>0$, as $s\to 0$,
\[
 J^s(ct,0,t)-J^0(ct,0,t)
 =\beta s\left[1-\left(\frac a\alpha-1\right)\frac{c^2}{4}\right]
 +O(s^2).
\]
The saving and the loss balance to first order precisely when
\[
 \left(\frac a\alpha-1\right)\frac{c^2}{4}=1,
 \quad\text{or equivalently}\quad
 c=2\sqrt{\frac{\alpha}{a-\alpha}}=2p_c.
\]
For road diffusion to increase the horizontal spreading speed, the saving in dispersal cost must outweigh the loss of growth time at the classical Fisher--KPP front $c=2$. At this speed, the two effects balance to first order when $a=2\alpha$. Hence, for compactly supported data, the road increases the horizontal spreading speed if and only if $a>2\alpha$.

For compactly supported data in the intermediate regime
$\alpha<a\le2\alpha$, the road facilitates long-distance dispersal
even though the spreading speed remains two in every direction
(Remark~\ref{rem:far-field}). Theorem~\ref{th:phase} gives
\[
 \lim_{t\to\infty}-\frac1t\log u(ct,0,t)=J(c,0,1),\quad c>2.
\]
By \eqref{eq:activation}, $s^*(c,0,1)>0$ precisely when $c>2p_c$.
Thus $J(c,0,1)=c^2/4-1$ for $2<c\le2p_c$, whereas
\[
 0<J(c,0,1)<\frac{c^2}{4}-1,\quad c>2p_c.
\]
Along these rays the population density is exponentially larger than it would be without the road, yet it still decays exponentially to zero. Road storage reduces the time available for reproduction, so the gain in dispersal at the front is insufficient to accelerate the spread.

\subsection{The interplay between road diffusion and initial decay}\label{sec:interplay}

Suppose $a>2\alpha$ and fix the initial decay rate $\varpi>0$. For each $\theta\in[0,\pi/2]$, let $(\xi^*(\theta),0)$ and $s^*(\theta)$ be the starting point and local time of the optimal path to $R_\varpi(\theta)\mathbf e_\theta$ at $t=1$. By Proposition~\ref{pr:tail-path} and Theorem~\ref{th:tails},
\begin{align*}
 \xi^*(\theta)>0 &\iff R_\varpi(\theta)>R_0(\theta),\\
 s^*(\theta)>0 &\iff R_\varpi(\theta)>R^{\rm KPP}_\varpi(\theta).
\end{align*}
Thus $\xi^*(\theta)>0$ identifies the directions in which the initial tail increases the speed, while $s^*(\theta)>0$ identifies those in which the road increases the speed. Table~\ref{tab:front-mechanisms} relates these two effects to the geometry of the front in Theorem~\ref{th:tail-shape}.

\begin{table}[H]
\centering
\caption{Sources of speed enhancement in direction $\theta$ for $a>2\alpha$.}
\label{tab:front-mechanisms}
\smallskip
\small
\setlength{\tabcolsep}{3pt}
\renewcommand{\arraystretch}{1.25}
\begin{tabular*}{\linewidth}{@{\extracolsep{\fill}}ccll@{}}
\hline
$\xi^*(\theta)$ & $s^*(\theta)$ & \textbf{Source of enhancement} & \textbf{Front geometry}\\
\hline
$0$  & $0$  & Neither & Circular arc of radius two\\
$0$  & $>0$ & Road alone & Enhanced arc of $\partial\Omega_0$\\
$>0$ & $>0$ & Road and initial tail & Line segment\\
$>0$ & $0$  & Initial tail alone & KPP parabolic arc\\
\hline
\end{tabular*}
\end{table}

For $p_*<\varpi<p^*$, all four cases occur (Figure~\ref{fig:tail-fronts}(c)). As $\theta$ increases from $0$ to $\pi/2$, the speed is enhanced first by the road alone, then by both the road and the tail, then by the tail alone, and finally by neither. Along the line segment, $\xi^*(\theta)$ increases strictly and $s^*(\theta)$ decreases strictly. The starting point is farthest from the origin where the local time vanishes and the segment meets the KPP parabola (Lemma~\ref{le:tail-time} and Remark~\ref{rem:tail-cutoff}).

For $p_*\le\varpi<p^*$, the lower endpoint of the segment lies below height $2\sin\theta_0$, while the KPP parabola meets the circle at angle $\arccos\varpi>\theta_0$. Since $R_\varpi(\theta_0)\ge2$ and the height increases strictly with $\theta$, \eqref{eq:tail-cutoff} gives $\xi^*(\theta)>0$ near $\theta_0$. At the horizontal tip, $\xi^*(0)=0$ by Remark~\ref{rem:tail-cutoff}. Thus the horizontal speed agrees with that for compactly supported data even though the tail still increases the speed in some oblique directions.

\subsection{Flux weights and vanishing storage}\label{sec:vanishing}

The two fields have the same diffusivity and growth rate, but the road condition in \eqref{dbc} allows different flux weights $\mu$ and $\nu$. For both classes of initial data, the dual formula \eqref{eq:commondual} depends on $y$ through $|y|$ and on the weights through their sum $m=\mu+\nu$. Thus the front is
symmetric about the road even for asymmetric initial data, and
varying the weights at fixed $m$ leaves all spreading speeds
unchanged.

For fixed $a$ and $\alpha$, increasing $m$ reduces both the loss of growth time $\beta s=\alpha s/m$ and the contribution $bs=as/m$ of road diffusion to horizontal dispersal at a given local time $s$. To see the net effect, rewrite \eqref{eq:kappa} as
\[
 m\kappa(p)+\alpha\kappa(p)^2=\pos{(a-\alpha)p^2-\alpha}.
\]
Thus $\kappa(p)$ and $\Hr(p)$ decrease strictly with $m$ for $|p|>p_c$ and remain unchanged for $|p|\le p_c$. When $a>2\alpha$, the minimizing momentum $p_*$ for compactly supported data satisfies $p_*>p_c$. Evaluating $\Hr(p)/p$ at this momentum after increasing $m$ shows that the horizontal speed decreases strictly. Since $p_c$ depends only on $a/\alpha$, the thresholds $a=\alpha$ and $a=2\alpha$ remain unchanged.

To recover the model in \cite{HuangPartI}, we now set $\mu=\nu=1$ and $a=2a_{\mathrm W}$, so that $m=2$, $b=a_{\mathrm W}$ and $\beta=\alpha/2$. At $\alpha=0$ the road condition in \eqref{dbc} reduces to $\db{u_y}=-2a_{\mathrm W}u_{xx}$ with $\db{u}=0$.

Fix $a_{\mathrm W}>0$ and let $\alpha\to0$. The minimizing local times remain bounded on compact subsets of $\bbR^2\times\bbR_+$, since $J^s(X,t)\ge s^2/(4t)-t$ and $J^0(X,t)$ is locally bounded. For bounded $s\ge0$ we have locally uniformly in $(X,t)$
\[
 \varphi(X,t;s)=J^s(X,t)+t
 \to\frac{x^2}{4(t+a_{\mathrm W}s)}+\frac{(|y|+s)^2}{4t}.
\]
The limit is strictly convex in $s$. Compactness and uniqueness therefore give local uniform convergence of the minima and minimizers. In particular, $\sigma^*\to t$. Denoting the limiting minimizer by $s_0^*$, we obtain from Theorem~\ref{th:path} and \eqref{eq:clock}
\[
 t_0=\frac{\sigma^*s^*}{|y|+s^*}+\frac{\alpha}{2}s^*
 \to\frac{ts_0^*}{|y|+s_0^*},\quad s_0^*>0.
\]

By \eqref{eq:A}, $\Hr(p)\to1+p^2+a_{\mathrm W}^2p^4$ locally uniformly in $p$. We thus recover the action, the optimal path and the road Hamiltonian in \cite{HuangPartI}. Moreover, $p_c\to0$ by \eqref{eq:pc}, so every fixed $a_{\mathrm W}>0$ enhances horizontal spreading for compactly supported data once $\alpha$ is sufficiently small.

For positive storage, a question for further work is how the optimal local time $s^*$ and the loss of growth time $\beta s^*$ relate to the local time and road occupation time of a sticky diffusion. A probabilistic representation could also help determine whether the front position has a logarithmic correction to its
leading linear term.

\begin{appendices}
\section{Auxiliary results and proofs}\label{app:auxiliary}

\subsection{Comparison principle}\label{app:comparison}

\begin{proof}[Proof of Lemma~\ref{le:convert}]
The junction function $F(p,p_1,p_2)=(ap^2-\mu p_1-\nu p_2)/\alpha$
is continuous and decreasing in each normal slope. The field Hamiltonian
$H$ is convex and coercive, and Section~\ref{sec:road-hamiltonian}
identifies $\Hr$ as the limiter of \cite[Definition~A.12]{Imbert2017b}.

To apply \cite[Theorem~A.14]{Imbert2017b} locally, suppose $v-\phi$ has a local maximum at $(X_0,t_0)$ with $v(X_0,t_0)>c>0$. Replacing $v$ by $\max\{v,c-(t-t_0)\}$ preserves this maximum and removes the obstacle locally since $c-(t-t_0)$ is a subsolution in both formulations. For supersolutions, taking the minimum with a large constant ensures local boundedness.

It remains to verify weak continuity for positive viscosity
subsolutions $u$ in Definition~\ref{viscosity-def}, namely
\[
 u(X_0,t_0)=\limsup_{\substack{(X,t)\to(X_0,t_0)\\X\in\bH_i}}u(X,t),
 \quad X_0\in\Gamma,\quad i=\pm.
\]
We adapt \cite[Lemma~2.3]{Imbert2017a} using two properties.
First, $H(p,q)\to+\infty$ as $|q|\to\infty$ uniformly for bounded $p$.
Second, for fixed $p,r$, both $F(p,q,r)$ and $F(p,r,q)$ tend to
$+\infty$ as $q\to-\infty$ since $\mu,\nu>0$. The stronger requirement
$F\to+\infty$ as $\min\{p_1,p_2\}\to-\infty$ in \cite[(A.8)]{Imbert2017b}
fails here since $F(p,-M,\mu M/\nu)=ap^2/\alpha$.

Suppose the upper limit from one branch is strictly below $u(X_0,t_0)$,
where $X_0=(x_0,0)$. Set $d^2=(x-x_0)^2+(t-t_0)^2$. Choose $r>0$
so small that $u\le u(X_0,t_0)-\delta$ for some $\delta>0$ on
that open branch in the cylinder $d\le r$, $|y|\le r$.
On the other closed branch maximize $u-Ld^2-M|y|$ in this cylinder.
Fix $L$ large enough to exclude $d=r$, then choose $M$ large enough
to exclude $|y|=r$ and satisfy $M^2>2Lr$. An interior maximum would imply
\[
 0\ge 2L(t-t_0)+H(2L(x-x_0),M)\ge 1+M^2-2Lr>0.
\]
At the maximizing road point $u\ge u(X_0,t_0)$, so the gap $\delta$
allows any negative test slope $q$ on the first branch. With $M$
fixed, taking $q$ sufficiently negative makes all three terms in
\eqref{eq:weak} positive, a contradiction.
\end{proof}

\begin{proof}[Proof of Corollary~\ref{co:shift}]
As in \cite[proofs of Theorem~A.1 and Corollary~A.2]{Henderson2026},
fix $\tau,\eta,T>0$ and $K>T$. Set $w(X,t)=\underline v(X,t+\tau)-\eta$
and $w_K=\min\{w,K-t\}$. In the truncation argument of
\cite[Lemma~A.5]{HuangPartI}, only the road residual changes.
Approximate $\min\{s,K\}$ uniformly from below by smooth $\zeta$
with $0<\zeta'<1$. If $\zeta(w+t)-t-\phi$ has a local maximum of zero
where $\zeta(w+t)-t>0$, so does $w-\psi$ for $\psi=\zeta^{-1}(\phi+t)-t$.
With $\theta=\zeta'(w+t)$ the road residual satisfies
\[
 \alpha\phi_t+B[\phi]=\theta(\alpha\psi_t+B[\psi])
 -(1-\theta)(\alpha+a\theta\psi_x^2).
\]
Thus \eqref{eq:weak} is preserved, and uniform convergence gives
$w_K$ as a subsolution bounded above by $K$.

For fixed $K$ the bounded Lipschitz functions
\[
 g_{K,n}(X)=\min\{K,\inf_{Z\in E}(g(Z)+n|X-Z|)\}
\]
increase pointwise to $\min\{K,\widetilde g\}$ as $n\to\infty$.
We claim $w_K(\cdot,0)\le g_{K,n}$ for all large $n$. Otherwise,
along a subsequence, $g(Z_n)+n|X_n-Z_n|<w_K(X_n,0)\le K$
for some $X_n\in\bbR^2$, $Z_n\in E$. Since $\{g\le K\}$ is compact
and $|X_n-Z_n|\le K/n$, both sequences converge along a further
subsequence to some $Z\in E$. Upper semicontinuity and
\eqref{eq:subtrace} give $g(Z)\le w_K(Z,0)\le g(Z)-\eta$,
a contradiction. Since $g_{K,n}\le\widetilde g$, \eqref{eq:supertrace}
and Proposition~\ref{pr:comp} give $w_K\le\overline v$ on $(0,T)$.
Let $K\to\infty$, then $\eta\to0$, and recall that $T$ is arbitrary.
\end{proof}

\subsection{The parabolic problem}\label{app:parabolic}

Following Li and Wang \cite[Definition~3.1]{Li2017} and
Li, Su, Wang and Wang \cite[Definition~4.2]{Li2021}, set
$w_+=\mu$, $w_-=\nu$ and
\[
 \dd M=\sum_{i=\pm}w_i\dso_{\bH_i}\dd X+\alpha\dd x\big|_\Gamma,
 \quad \mathcal H=L^2(M).
\]
Let $\mathcal V$ consist of $v\in H^1(\bbR^2)$ paired with its
trace $v_\Gamma\in H^1(\bbR)$. A weak solution of \eqref{dbc}
belongs to $C([0,T],\mathcal H)\cap L^2(0,T;\mathcal V)$ for every
$T>0$, has initial value $u_0$ in $\mathcal H$ and satisfies
\[
 \frac{\dd}{\dd t}(u,\phi)_{\mathcal H}
 +a\int_\Gamma (u_\Gamma)_x(\phi_\Gamma)_x\dd x
 =\sum_{i=\pm}w_i\int_{\bH_i}
 \bigl(u(1-u)\phi-\nabla u\cdot\nabla\phi\bigr)\dd X
\]
in the sense of distributions in time for every $\phi\in\mathcal V$.

Since our main focus is on asymptotic spreading, we only sketch the parabolic regularity argument needed in Section~\ref{sec:convergence}.

\begin{proposition}\label{pr:parabolic}
For either class of data in Section~\ref{sec:initial-data}, \eqref{dbc}
admits a unique bounded weak solution, continuous and strictly positive
for $t>0$. Comparison holds. For $t\ge1$ the equations hold classically,
with $u_t,u_{xx}$ and the one-sided normal derivatives continuous
up to the road.
\end{proposition}

\begin{proof}
The diffusion form plus the squared $\mathcal H$ norm is coercive
on $\mathcal V$. The energy estimate extends \cite[Theorem~4.1]{Li2021}
to data in $\mathcal H$ by density. Truncation and iteration give
existence. Positive-part testing gives comparison, uniqueness and
$0\le u\le\max\{1,\norm{u_0}_\infty\}$, so the truncation is immaterial.
For nonnegative supersolutions $U$ outside the energy space, spatial cutoff errors vanish since $(u-U)_+\le u\in L^2(0,T;\mathcal H)$. The same positive-part test applies in an exterior domain with ordered lateral data, since the positive part of the difference has zero trace on the lateral boundary.

Away from $t=0$, we adapt the energy estimates of \cite[Section~4.1]{Li2017}
to horizontal and time difference quotients, retaining the road terms
in the mass and energy. Testing by time derivatives gives continuity
into $\mathcal V$ for $u,u_t,u_{xx}$ and their first horizontal
derivatives. Successive one-dimensional Sobolev embeddings give
continuity up to the road. Since $u_{yy}=u_t-u_{xx}-u(1-u)$, the
one-sided normal derivatives extend continuously to the road, and
integration by parts yields the road equation. The strong maximum
principle gives positivity in one field. At a road zero the Hopf
lemma would give a positive derivative into that field, contradicting
the road equation. Positivity in the other field follows.
\end{proof}

\begin{lemma}\label{le:density-bounds}
For either class of initial data in Section~\ref{sec:initial-data},
there exist $C,c>0$ and $c_0\in(0,1)$ such that
\begin{equation}\label{eq:bounds}
 0<u(X,t)\le1+Ce^{-ct},\quad X\in\bbR^2,\quad t>0,
\end{equation}
and, for every $Y\in E$,
\begin{equation}\label{eq:lower}
 u(X,t)\ge c_0 e^{-g(Y)},\quad |X-Y|\le1,\quad 1\le t\le2.
\end{equation}
\end{lemma}
\begin{proof}
For \eqref{eq:bounds} take $U=1+Ae^{-ct}(1+e^{-|y|/2})$ with
$A$ large enough that $U(\cdot,0)\ge u_0$. This is a field
supersolution for $c\le1/2$, and the road residual is
$Ae^{-ct}(m/2-2\alpha c)\ge0$ for $c\le m/(4\alpha)$.
Comparison gives \eqref{eq:bounds} with $C=2A$.

For \eqref{eq:lower}, choose a nonzero smooth compactly supported
$w_0\ge0$ with $e^{-g(Y)}w_0(X-Y)\le u_0(X)$ for all $Y\in E$.
Take $w_0\le u_0$ in case~\ref{data:compact}. In case~\ref{data:tails},
take $w_0\le C_0^{-1}e^{-\varpi}$ supported in $(-1,1)\times(-h,h)$.
Let $w$ solve \eqref{dbc} with datum $w_0$. Concavity of the field
reaction, linearity of the road equation and horizontal translation
invariance give
\begin{equation}\label{eq:translate}
 u(X,t)\ge e^{-g(Y)}w(X-Y,t),\quad Y\in E,\quad t>0.
\end{equation}

By Proposition~\ref{pr:parabolic}, $w$ is continuous and strictly positive on $\overline{B_1(0)}\times[1,2]$. Taking $c_0\in(0,1)$ below its minimum there, we obtain \eqref{eq:lower} from \eqref{eq:translate}.
\end{proof}

\end{appendices}

\bibliographystyle{alpha}
\bibliography{reference}
\end{document}